\ifdefined\synctex\synctex=1\relax\fi
\documentclass[11pt]{article}
\usepackage{amsmath,amsthm,amssymb,mathrsfs,indentfirst}
\usepackage[a4paper,textwidth=153mm,top=27mm,bottom=30mm]{geometry}
\usepackage{microtype}
\usepackage[bookmarksnumbered=true,pdfborder={0 0 0}]{hyperref}
\hypersetup{pdftitle={Finite Approximation and Quasicontinuity of Formal Balls with Discrete Radii},
  pdfauthor={Chongyun Zhao and Xiaoquan Xu}}

\newtheorem{thm}{Theorem}[section]
\newtheorem{prop}[thm]{Proposition}
\newtheorem{lem}[thm]{Lemma}
\newtheorem{cor}[thm]{Corollary}
\theoremstyle{definition}
\newtheorem{df}[thm]{Definition}
\newtheorem{ex}[thm]{Example}

\newtheorem{question}[thm]{Question}
\newtheorem{remark}[thm]{Remark}

\def\da{\mathord{\downarrow}}
\def\ua{\mathord{\uparrow}}

\DeclareMathOperator{\Fin}{Fin}
\DeclareMathOperator{\fin}{fin}
\DeclareMathOperator{\cfin}{compfin}
\DeclareMathOperator{\rad}{rad}
\DeclareMathOperator{\dist}{dist}
\DeclareMathOperator{\Max}{Max}
\DeclareMathOperator{\Min}{Min}
\newcommand{\Nzero}{\mathbb{N}_0}
\newcommand{\R}{\mathbb{R}}
\newcommand{\clB}{\overline{B}}
\newcommand{\sm}{\sqsubseteq_{\mathrm{S}}}
\newcommand{\sint}{\operatorname{int}_{\sigma}}
\newcommand{\doi}[1]{\href{https://doi.org/#1}{doi:\nolinkurl{#1}}}
\makeatletter
\renewcommand*{\@fnsymbol}[1]{\ensuremath{\ifcase#1\or\ast\or\dagger\or\ddagger
  \or\mathsection\or\mathparagraph\or\Vert\or\ast\ast\or\dagger\dagger
  \or\ddagger\ddagger\else\@ctrerr\fi}}
\makeatother
\date{}

\begin{document}
\title{Finite approximation and quasicontinuity\\
  of formal balls with discrete radii\thanks{This research was supported by the
  National Natural Science Foundation of China (Nos. 12471070 and 12071199).}}
\author{
  Chongyun Zhao$^{a}$, Xiaoquan Xu$^{b,}$\thanks{Corresponding author:
  \href{mailto:xiqxu2002@163.com}{\texttt{xiqxu2002@163.com}}.}\\[5pt]
  {\small $^{a}$School of Mathematics, Sichuan University, Chengdu 610065, China}\\[2pt]
  {\small $^{b}$School of Computer Engineering, Nanchang Institute of Technology,}\\[-2pt]
  {\small Nanchang 330044, China}}
\maketitle

\noindent\textbf{Abstract.}
Let $X$ be a nonempty complete metric space and $S$ consist of zero and a
strictly decreasing sequence of positive radii tending to zero.
For the formal-ball poset $B_S(X)=X\times S$, we characterize the
finite-set way-below relation by an order condition and a metric covering
condition, and identify its finite approximation numbers with
open-ball covering numbers of spheres.
Quasicontinuity is equivalent to compactness of all admissible
positive-radius spheres, and also to first-countability, core-compactness
and local compactness of the Scott space. The latter space is always sober
and Fr\'echet--Urysohn, even without quasicontinuity. For proper metric spaces, we characterize
Scott-compact saturated sets and show that the Scott space is coherent
exactly when the base is discrete.
Two radius levels suffice for finite approximation in the
quasicontinuous case; one suffices exactly when the poset is
continuous, equivalently algebraic. For locally compact $X$,
quasialgebraicity is equivalent to zero-dimensionality and compactness
of the admissible spheres; for complete ultrametric spaces,
quasicontinuity already implies quasialgebraicity.
Proper metric spaces that are not zero-dimensional thus yield geometric
counterexamples to both of Xu's interval questions. We also
relate the interval counterexamples of Shen, Xi and Zhao and of
Chen, Kou and Yang to the dyadic formal-ball model by sub-dcpo
embeddings. We characterize finite-dimensional Banach spaces by
quasicontinuity, recover the real dimension from the growth of
approximation numbers, and show how to recover the metric of a
geodesic space from the order and the prescribed radii.



\section{Introduction}\label{sec:intro}
The use of formal balls to embed metric spaces into ordered spaces
goes back to Weihrauch and Schreiber \cite{WS}; see Hattori \cite{Hattori}
for a survey of order and topological properties of formal-ball posets.
In the usual formal-ball model of a metric space, every formal ball
$(x,r)$ is the supremum of the chain $(x,r+1/n)$, $n\geq1$.
This approximation depends on the choice of radii.
Edalat and Heckmann \cite{EH} showed that the full formal-ball poset of
a complete metric space is a continuous dcpo and that the relative
Scott topology on its maximal elements recovers the metric topology.
What remains of this approximation process when the available
positive radii form a strictly decreasing sequence with limit zero?

For such a set $S$ of radii (including zero), we allow all centers
in $X$ and retain the comparison rule
\[
 (x,r)\leq(y,s)\quad\Longleftrightarrow\quad d(x,y)\leq r-s.
\]
We denote the resulting poset by $B_S(X)$.
Restricting only the radii distinguishes our model from the quasi-ideal
construction of Goubault-Larrecq and Ng \cite[Definition~8.5]{GLNg},
which also changes the order.
Ng and Ho \cite[Theorem~3.25]{NgHo} studied approximation by finite
sets of equal-radius balls in the full formal-ball model of a
Yoneda-complete quasi-metric space. Restricting the radii can change
which finite sets approximate a given formal ball, even for an
ordinary complete metric space. We therefore compute the
approximation relation in the restricted poset itself.
In particular, the directed suprema of positive radius behave quite
differently from those in the full model. Consequently, the classical
continuity results for full formal balls do not give the classification
below by restriction.

The key distinction is between positive and zero radii. A directed
supremum of positive radius is attained, whereas a directed set
whose radii tend to zero can approach a maximal element without
ever reaching it. These two cases give separate tests for a finite
set $F$ to be way below $(x,r)$: some member of $F$ must lie below
$(x,r)$, and the open balls represented by $F$ must cover the closed
metric ball $\clB(x,r)$ (Theorem~\ref{thm:finitecover}).
When $(x,r)$ itself is included in $F$, its open ball covers
everything except the sphere of radius $r$. Theorem~\ref{thm:entropy}
makes this observation quantitative through the identity
\[
 c_\delta(x,r)=N^\circ(C(x,r),\delta).
\]

Our main classification results are as follows.
\begin{enumerate}
\item $B_S(X)$ is quasicontinuous precisely when all admissible
positive-radius spheres are compact (Theorem~\ref{thm:spheres}).
Compactness of the corresponding closed balls is not required.
In the quasicontinuous case, two radius levels per finite
approximation suffice. One level suffices precisely when no admissible
positive radius occurs as a distance in $X$, a condition that also
characterizes continuity and algebraicity (Theorem~\ref{thm:onelevel}).
\item The Scott space of $B_S(X)$ is always sober and
Fr\'echet--Urysohn (Theorem~\ref{thm:fu_sober}). At a positive-radius
ball $(x,r)$, compactness of $C(x,r)$ is equivalent to
first-countability, core-compactness and local compactness at that point
(Theorem~\ref{thm:local_topology}). Globally, quasicontinuity,
first-countability, core-compactness, local hypercompactness and
local compactness are equivalent. In particular, no countability assumption on $X$
is needed for the equivalence between quasicontinuity and
first-countability in this model; compare the theorem for countable
dcpos of Chen, Kou and Yang \cite{CKY}. The general correspondence
between quasicontinuous domains and locally hypercompact sober spaces
is known \cite{Erne}; the sphere criterion explains precisely when
these properties hold here.
\item Scott-compact saturated subsets have closed bounded maximal
traces and only finitely many minimal elements at each positive
radius level. For proper metric spaces these conditions are also
sufficient, and yield a coherence criterion
(Theorem~\ref{thm:compact_saturated} and Corollary~\ref{cor:coherence}).
\item Under quasicontinuity, quasialgebraicity is determined by
finite compact approximations at maximal elements
(Theorem~\ref{thm:maxqa}). For locally compact $X$, the extra condition
is exactly that $X$ have a clopen basis (Theorem~\ref{thm:qa}).
For complete ultrametric spaces, we establish the equivalence of
quasicontinuity and quasialgebraicity without assuming local
compactness (Theorem~\ref{thm:ultrametric}).
\end{enumerate}

One application concerns the role of the unit interval in domain
theory. Jia, Li and Luan \cite{JLL} proved that every nonalgebraic
continuous domain admits $[0,1]$ as a Scott-continuous retract.
Xu \cite[Theorem~3.1]{Xu} proved that every nonquasialgebraic
quasicontinuous domain admits a surjective monotone Lawson-continuous
map onto $[0,1]$. He also asked whether the interval must occur as a
Scott-continuous retract or as a sub-dcpo of every such domain
\cite[Questions~3.6 and~3.7]{Xu}.
Shen, Xi and Zhao \cite{SXZ} and Chen, Kou and Yang \cite{CKY}
gave negative answers. Our contribution is a geometric criterion
producing a family of examples: every proper metric space that
is not zero-dimensional gives one.
We further represent the constructions of \cite{SXZ} and \cite{CKY}
as sub-dcpos of the dyadic formal-ball model, with a greatest element
adjoined in the latter case. Thus we do not claim the first negative
answers to Xu's questions. The contribution here is their connection
with a uniform family of metric models and the geometric classification
of those models. We also characterize finite-dimensional Banach spaces
by quasicontinuity, recover the real dimension from the growth of the
covering numbers, and obtain an order-theoretic reconstruction of
geodesic metrics when the numerical radii are fixed.

Section~\ref{sec:prelim} introduces discrete formal balls and basic
order-theoretic facts. Section~\ref{sec:cover} establishes the
finite approximation and covering number formulas.
Section~\ref{sec:levels} characterizes quasicontinuity, continuity,
algebraicity and optimal radius levels.
Section~\ref{sec:topology} studies Scott topological properties.
Section~\ref{sec:qa} is devoted to quasialgebraicity and
zero-dimensionality. Section~\ref{sec:apps} gives applications to the
interval questions and to normed linear spaces, and
Section~\ref{sec:conclusion} concludes with further questions.

\section{Preliminaries and the discrete formal-ball poset}\label{sec:prelim}

We first recall some basic notions concerning
finite approximation in dcpos and then introduce
the discrete formal-ball poset studied in this paper.

We use the terminology of \cite{CLD,HK}. For the origins of
quasicontinuity, see Gierz, Lawson and Stralka \cite{GLS}. A subset $D$ of a poset $P$
is \emph{directed} if it is nonempty and every pair of elements of $D$
has an upper bound in $D$. A \emph{dcpo} is a poset in which every
directed subset has a supremum. We do not require a least element.
For $A\subseteq P$, write
\[
 \ua A=\{y\in P:a\leq y\text{ for some }a\in A\},
 \qquad \ua x=\ua\{x\},
\]
and use $\da A$ and $\da x$ dually. An upper set $U$ is \emph{Scott open}
if $\sup D\in U$ implies $D\cap U\ne\varnothing$ for every directed $D$.
We denote the Scott topology by $\sigma(P)$. A map between dcpos is
Scott continuous if and only if it is monotone and preserves directed
suprema.

Let $P$ be a dcpo. For nonempty subsets $A,H$ of $P$, write $A\ll H$ if,
for every directed set $D\subseteq P$,
\[
 \sup D\in\ua H\quad\Longrightarrow\quad D\cap\ua A\ne\varnothing.
\]
We abbreviate $A\ll\{x\}$ to $A\ll x$ and $\{y\}\ll x$ to $y\ll x$.
An element $k$ is \emph{compact} if $k\ll k$. A nonempty finite set $F$
is a \emph{compact finite set} if $F\ll F$; its members need not be
compact elements.

A dcpo is \emph{continuous} if, for every $x$, the elements way below
$x$ form a directed set with supremum $x$. It is \emph{algebraic} if the
same holds for the compact elements below $x$. Every algebraic dcpo is
continuous: if $y\ll x$, some compact element below $x$ lies above $y$.

Write $\Fin(P)$ for the set of all nonempty finite subsets of $P$.
The \emph{Smyth preorder} on $\Fin(P)$ is given by
\[
 F\sm G\quad\Longleftrightarrow\quad \ua G\subseteq\ua F.
\]
For $x\in P$, put
\begin{align*}
 \fin(x)&=\{F\in\Fin(P):F\ll x\},\\
 \cfin(x)&=\{F\in\Fin(P):F\ll F,\ x\in\ua F\}.
\end{align*}
Testing $F\ll x$ against $\{x\}$ gives $x\in\ua F$. Also, $F\ll F$
means precisely that $\ua F$ is Scott open. For finite $F$, $\ua F$ is
Scott compact whether or not it is open: an open cover needs only one
member for each generator. In particular, $\cfin(x)\subseteq\fin(x)$.

A family $\mathcal A\subseteq\Fin(P)$ \emph{approximates} $x$ if it is
directed in the Smyth preorder and
\begin{equation}\label{eq:intersection}
 \bigcap_{A\in\mathcal A}\ua A=\ua x.
\end{equation}
The dcpo $P$ is \emph{quasicontinuous} if $\fin(x)$ approximates every
$x$, and \emph{quasialgebraic} if $\cfin(x)$ does so.
A \emph{finite-approximation basis}, or \emph{fin-basis}, is a family
$\mathcal B\subseteq\Fin(P)$ for which $\mathcal B\cap\fin(x)$
approximates $x$ for every $x\in P$.

For nonempty $\mathcal A$, condition~\eqref{eq:intersection} says that
$\{x\}$ is a supremum of
$\mathcal A$ in the Smyth preorder, as in \cite[Definition~3.8]{NgHo}.
Indeed, $G$ is an upper bound exactly when $\ua G$ is contained in the
intersection on the left. To test the reverse inclusion in
\eqref{eq:intersection}, it suffices to take singleton upper bounds.

In the study of finite approximation, one often
needs to refine a family of finite sets inside
a prescribed upper set.

We recall the following consequence of Rudin's
lemma \cite[Lemma~III-3.3]{CLD},
given in
\cite[Corollary~III-3.4]{CLD}.

Let $\mathcal A$ be a Smyth-directed family of
nonempty finite subsets of a dcpo $P$, and let
$G,H$ be nonempty subsets of $P$.
If $G\ll H$ and
\[
 \bigcap_{A\in\mathcal A}\ua A\subseteq\ua H,
\]
then there exists $A\in\mathcal A$ such that
\[
 \ua A\subseteq\ua G.
\]

The following local refinement property is a
special case of this corollary.

\begin{lem}[Local refinement]\label{lem:cofinal}
Suppose that $\mathcal A\subseteq\Fin(P)$ approximates
$x$ in a dcpo $P$. If $W$ is an upper set meeting
every directed set whose supremum is at least $x$,
then $\ua A\subseteq W$ for some $A\in\mathcal A$.
This applies both to Scott-open neighborhoods of $x$
and to $W=\ua F$ with $F\ll x$.
\end{lem}
\begin{proof}
Since $W$ is an upper set, the assumption on $W$
is equivalent to $W\ll x$. Moreover, since
$\mathcal A$ approximates $x$, we have
\[
 \bigcap_{A\in\mathcal A}\ua A=\ua x.
\]

Applying \cite[Corollary~III-3.4]{CLD}
with $G=W$ and $H=\{x\}$, we obtain
some $A\in\mathcal A$ such that
\[
 \ua A\subseteq\ua W=W.
\]

The last assertion follows from the definition
of Scott openness and the relation $F\ll x$,
respectively.
\end{proof}

We next recall two standard characterizations of
quasicontinuity and quasialgebraicity.

By \cite[Exercise~III-3.19(i)]{CLD}, a dcpo is
quasicontinuous whenever each of its elements can
be approximated by a Smyth directed family of
nonempty finite sets that are way below it.
Equivalently, a dcpo is quasicontinuous if and only
if it admits a fin-basis
\cite[Proposition~3.9]{NgHo}.

Furthermore, a quasicontinuous dcpo is
quasialgebraic if and only if its Scott topology
has a basis of compact open sets.
The nonempty compact open sets are precisely
 those of the form $\ua F$,
where $F$ is a nonempty finite set satisfying
$F\ll F$; see
\cite[Exercise~III-3.24(iii)--(iv)]{CLD}.

For later use, we summarize these facts in the
following proposition.

\begin{prop}\label{prop:local}
A dcpo with a fin-basis is quasicontinuous. In particular, every
quasialgebraic dcpo is quasicontinuous. Moreover, a dcpo is
quasialgebraic if and only if, for each $x\in U\in\sigma(P)$, there is
an $F\in\Fin(P)$ such that $F\ll F$ and $x\in\ua F\subseteq U$.
\end{prop}
\begin{proof}
The first assertion follows from
\cite[Proposition~3.9]{NgHo}.
If $P$ is quasialgebraic, then the family of
all compact finite subsets of $P$ is a fin-basis.
Hence $P$ is quasicontinuous.

Suppose that $P$ is quasialgebraic.
For each $x\in U\in\sigma(P)$, the family
$\cfin(x)$ approximates $x$.
By Lemma~\ref{lem:cofinal}, there exists
$F\in\cfin(x)$ such that $\ua F\subseteq U$.
This proves necessity.

Conversely, suppose that the stated local
condition holds.
Fix $x\in P$. Taking $U=P$ shows that
$\cfin(x)$ is nonempty.

Let $F_1,F_2\in\cfin(x)$.
Since $\ua F_1$ and $\ua F_2$ are Scott open,
their intersection is a Scott-open neighborhood
of $x$. Hence there exists $F\in\cfin(x)$
such that
\[
 \ua F\subseteq\ua F_1\cap\ua F_2.
\]
Thus $\cfin(x)$ is Smyth directed.

For every $y\notin\ua x$, the set
$P\setminus\da y$ is a Scott-open neighborhood
of $x$. By assumption, there exists
$F\in\cfin(x)$ such that $y\notin\ua F$.
Consequently,
\[
 \bigcap_{F\in\cfin(x)}\ua F=\ua x.
\]
Therefore $P$ is quasialgebraic.
\end{proof}

We now turn to the formal-ball construction
with discrete radii and establish its basic
order-theoretic properties.

Unless otherwise stated, $(X,d)$ is a nonempty complete metric
space. We write
\[
 B(x,r)=\{z:d(x,z)<r\},\quad \clB(x,r)=\{z:d(x,z)\leq r\},\quad
 C(x,r)=\{z:d(x,z)=r\}.
\]
Here $\clB(x,r)$ denotes a closed metric ball, not necessarily the
closure of $B(x,r)$. In particular, $B(x,0)=\varnothing$ and
$\clB(x,0)=C(x,0)=\{x\}$. We use $\Nzero=\{0,1,2,\ldots\}$.

We denote by
\[
 D(X)=\{d(x,y):x,y\in X\}
\]
the \emph{distance set} of $X$, that is, the
set of all distances realized in $X$. Clearly,
$r\in D(X)$ if and only if $C(x,r)\ne\varnothing$
for some $x\in X$. When it is necessary to specify the metric,
we write $D_d(X)$ instead of $D(X)$.

A subset of a topological space is called
\emph{clopen} if it is both open and closed.

A topological space is called
\emph{zero-dimensional} if it has a basis
consisting of clopen sets. Equivalently, for
any point $x$ and any open neighborhood $U$
of $x$, there exists a clopen set $V$ such that
\[
 x\in V\subseteq U.
\]

A metric space $(X,d)$ is called \emph{proper}
if every closed bounded subset of $X$ is compact.
Equivalently, every closed metric ball
$\clB(x,r)$ is compact.
Every proper metric space is complete and
locally compact.
\begin{df}\label{def:model}
Let $(X,d)$ be a nonempty metric space. Fix a set of admissible radii
\begin{equation}\label{eq:S}
 S=\{0\}\cup\{r_n:n\in\Nzero\},\qquad
 r_0>r_1>\cdots>0,\qquad r_n\longrightarrow 0,
\end{equation}
and put $S_+=S\setminus\{0\}$. By \emph{discrete radii} we mean that
the positive levels are isolated; zero is their only accumulation point.
The poset of formal balls with these radii, denoted by $B_S(X)$, is
\begin{equation}\label{eq:order}
 B_S(X)=X\times S,\qquad
 (x,r)\leq(y,s)\quad\Longleftrightarrow\quad d(x,y)\leq r-s.
\end{equation}
We write $\rad(x,r)=r$. A formal ball is a pair, not a subset of $X$;
distinct pairs can represent the same closed metric ball.
\end{df}

We briefly recall the classical formal-ball
construction of Edalat and Heckmann \cite{EH};
see also \cite[Example~V-6.8]{CLD}.

For a complete metric space $(X,d)$, the full
formal-ball poset $X\times[0,\infty)$, equipped
with the order
\[
 (x,r)\leq(y,s)
 \quad\Longleftrightarrow\quad
 d(x,y)\leq r-s,
\]
is a continuous dcpo.
If $\{(x_i,r_i):i\in I\}$ is a directed family
of formal balls, then its supremum is given by
\[
 \sup_{i\in I}(x_i,r_i)
 =\left(x,\inf_{i\in I}r_i\right),
\]
where $x$ is the limit of the net of centers.
Moreover, its maximal elements are precisely the
formal balls of radius zero, and the relative Scott
topology on the maximal elements coincides with
the original metric topology.

In contrast to the full formal-ball construction,
the restriction of the admissible radii to $S$
imposes additional constraints on directed sets
and chains. In particular, as we shall see below,
every directed supremum of positive radius is
attained, and every chain is at most countable.

\begin{prop}\label{prop:order}
The relation in~\eqref{eq:order} is a partial order. Its maximal elements
are the pairs $(x,0)$, and every chain order-embeds into
$\Nzero\cup\{\infty\}$ with $\infty$ as its greatest element.
\end{prop}
\begin{proof}
Reflexivity is immediate and transitivity follows from the triangle
inequality. Radii decrease weakly along the order, and comparable balls
of the same radius are equal. This proves antisymmetry and shows that a
chain has at most one element at each level. The map sending radius
$r_n$ to $n$ and radius zero to $\infty$ restricts to an order embedding
on each chain. A zero-radius pair is maximal, whereas
$(x,r_n)<(x,r_{n+1})$ for all $n$.
\end{proof}

\begin{thm}[Directed suprema and completeness]\label{thm:dcpo}
For an arbitrary nonempty metric space $X$, the poset $B_S(X)$ is a
dcpo if and only if $X$ is complete. In the complete case, let
$D\subseteq B_S(X)$ be directed and set $u=\inf_{q\in D}\rad(q)$.
If $u>0$, then $D$ has a greatest element of radius $u$.
If $u=0$, the net of centers converges to a point $x\in X$ and
$\sup D=(x,0)$. In particular, every directed supremum of positive
radius is attained and $\sup_{n\in\Nzero}(x,r_n)=(x,0)$.
\end{thm}
\begin{proof}
Suppose first that $X$ is complete.
Since $S$ is closed and has only finitely many elements above any
positive threshold, $u>0$ implies that $u$ is attained by some
$q_0\in D$. For each $q\in D$, take $q'\in D$ above both $q$ and
$q_0$. Then $u\leq\rad(q')\leq\rad(q_0)=u$, so $q'=q_0$.
Thus $q_0$ is the greatest element of $D$.

If $u=0$, let $D$ index the net of its centers in the order of $D$.
For $p=(a,t)$ and $q=(b,s)$ in $D$, a common upper bound in $D$
gives $d(a,b)\leq t+s$. Consequently, for any $\varepsilon>0$,
the tail above an element of radius less than $\varepsilon/2$
has centers at pairwise distance less than $\varepsilon$.
The center net is Cauchy and converges to some $x\in X$.
For any $(a,t)\in D$, the centers of the tail above it lie at
distance at most $t$ from $a$. Passing to the limit yields
$d(a,x)\leq t$, so $(x,0)$ is an upper bound of $D$.
Every upper bound must have radius zero and its center must be
$x$, since $D$ has elements of arbitrarily small radius.
Therefore $(x,0)=\sup D$. The statement about the chain
$(x,r_n)$ follows.

Conversely, assume that $B_S(X)$ is a dcpo and let $(x_j)_{j\geq1}$
be a Cauchy sequence in $X$. Choose a subsequence $(x_{j_n})_{n\in\Nzero}$
such that for each $n$, all terms with index at least $j_n$ are
at pairwise distance at most $r_n-r_{n+1}>0$.
Then $(x_{j_n},r_n)\leq (x_{j_{n+1}},r_{n+1})$ for every $n$.
Its supremum has radius zero, say $(x,0)$. In particular,
$d(x_{j_n},x)\leq r_n\to0$. As the original sequence is Cauchy,
it converges to $x$. Hence $X$ is complete.
\end{proof}

We record two families of Scott-open sets that
will be used repeatedly below. The first controls
the radius scale, while the second describes
neighborhoods of maximal elements.
\begin{lem}[Two kinds of Scott neighborhoods]\label{lem:cutopen}
For $p\in B_S(X)$, $x\in X$, and $\delta,\varepsilon>0$, the sets
\begin{align*}
 V_\delta(p)&=\ua p\ \cup\ \{q\in B_S(X):\rad(q)\leq\delta\},\\
 W_\varepsilon(x)&=\{(a,t)\in B_S(X):d(x,a)+t<\varepsilon\}
\end{align*}
are Scott open. The sets $W_\varepsilon(x)$ form a neighborhood basis
at $(x,0)$.
\end{lem}
\begin{proof}
Both sets are upper, the second by the triangle inequality. A directed
supremum of positive radius is attained. If $\sup D=(z,0)$, then $D$
contains balls of arbitrarily small radius or a ball of radius zero,
so $D$ meets $V_\delta(p)$. If also $d(x,z)<\varepsilon$, choose
$(a,t)\in D$ with $2t<\varepsilon-d(x,z)$. Then
$d(x,a)+t\leq d(x,z)+2t<\varepsilon$, so $D$ meets $W_\varepsilon(x)$.
Finally, any Scott-open $U$ containing $(x,0)$ contains some $(x,r_n)$
by Theorem~\ref{thm:dcpo}. Thus
$(x,0)\in W_{r_n}(x)\subseteq\ua(x,r_n)\subseteq U$.
\end{proof}

\begin{cor}[Scott openness test]\label{cor:open_test}
An upper set $U\subseteq B_S(X)$ is Scott open if and only if,
for each $(x,0)\in U$, there is an $\varepsilon>0$ such that
$W_\varepsilon(x)\subseteq U$.
\end{cor}
\begin{proof}
Necessity follows from Lemma~\ref{lem:cutopen}. For sufficiency,
a directed set with supremum in $U$ meets $U$ immediately if the
supremum has positive radius, because it is attained. If the
supremum is $(x,0)\in U$, the directed set meets the Scott-open
neighborhood $W_\varepsilon(x)\subseteq U$. This proves Scott openness.
\end{proof}

By Theorem~\ref{thm:dcpo} and the directed supremum formula for full
formal balls, $B_S(X)$ is a sub-dcpo of $X\times[0,\infty)$.
Its inclusion is therefore Scott continuous. Nevertheless, the
relative Scott topology from the full model need not equal
$\sigma(B_S(X))$. For each $r\in S_+$, the level $X\times\{r\}$
is discrete in the Scott topology of $B_S(X)$ by Lemma~\ref{lem:cutopen},
while in the full model it carries the metric topology, as follows
from the usual strict inequality for the way-below relation
\cite{EH}. In particular, when $X$ is not discrete, the Scott topology
of the restricted poset is strictly finer than the relative one.

\section{Finite approximation and covering numbers for formal balls}\label{sec:cover}
In this section, we characterize the finite-set
way-below relation on $B_S(X)$ in terms of metric
ball coverings. We then investigate the minimum
size of a finite approximation at a prescribed
scale.

Recall that, for a quasicontinuous domain $P$ and
a nonempty subset $H\subseteq P$, the set of
elements approximated by $H$ coincides with the
Scott interior of $\ua H$, that is,
\[
 \{x\in P:H\ll x\}
 =\operatorname{int}_{\sigma(P)}(\ua H);
\]
see \cite[Proposition~III-3.6]{CLD}.

This result provides a topological description of
the way-below relation under the assumption of
quasicontinuity. However, quasicontinuity of the
discrete formal-ball poset $B_S(X)$ is not assumed
in the present section.

Our aim is to obtain a geometric characterization
of the finite-set way-below relation directly from
the structure of $B_S(X)$ and to establish the
corresponding Scott interior formula without
assuming quasicontinuity.

Throughout the rest of the paper, we write
$\sint$ for the interior operator with respect
to the Scott topology $\sigma(B_S(X))$ whenever
the ambient dcpo is clear from the context.

For any subset $F\subseteq B_S(X)$, write
\[
 O_F=\bigcup_{(a,t)\in F}B(a,t),\qquad
 K_F=\bigcup_{(a,t)\in F}\clB(a,t).
\]
Identifying each $x\in X$ with the maximal element $(x,0)$,
we have
\[
 K_F=\{x\in X:(x,0)\in\ua F\}.
\]
The distinction between $K_F$ and $O_F$ is essential.

\begin{thm}[Exact covering formula]\label{thm:finitecover}
For $p=(x,r)\in B_S(X)$ and every nonempty $F\subseteq B_S(X)$,
\begin{equation}\label{eq:finitecover}
 F\ll p\quad\Longleftrightarrow\quad
 p\in\ua F\ \text{ and }\ \clB(x,r)\subseteq O_F.
\end{equation}
Moreover, $\{p\in B_S(X):F\ll p\}=\sint(\ua F)$, where the interior is
taken in the Scott topology of $B_S(X)$.
\end{thm}
\begin{proof}
Assume $F\ll p$. The singleton directed set $\{p\}$ gives $p\in\ua F$.
For any $z\in\clB(x,r)$, the chain $(z,r_n)$ has supremum $(z,0)\geq p$.
Thus $(a,t)\leq(z,r_n)$ for some $(a,t)\in F$ and some $n$, whence
$d(a,z)\leq t-r_n<t$. This proves the covering condition.

Conversely, suppose the two conditions hold, and let $\sup D\geq p$
for a directed set $D$. If $\rad(\sup D)>0$, the supremum belongs to
$D$ and lies in $\ua p\subseteq\ua F$. Otherwise $\sup D=(z,0)$ with
$z\in\clB(x,r)$. Choose $(a,t)\in F$ with $d(a,z)<t$. By
Lemma~\ref{lem:cutopen}, $W_t(a)$ is a Scott-open neighborhood of
$(z,0)$ contained in $\ua F$. Thus $D$ meets $\ua F$ in either case.

For the last assertion, let $I_F=\{p:F\ll p\}$. This is an upper set
contained in $\ua F$. By the definition of Scott openness, we have
\[
 \sint(\ua F)\subseteq I_F.
\]

It remains to show that $I_F$ is Scott open.
Let $D\subseteq B_S(X)$ be directed with
$\sup D\in I_F$.
If $\rad(\sup D)>0$, then
$\sup D\in D$ by Theorem~\ref{thm:dcpo},
and hence $D\cap I_F\ne\varnothing$.

Otherwise, write $\sup D=(z,0)$.
By~\eqref{eq:finitecover}, we have $z\in O_F$.
Choose $(a,t)\in F$ such that $d(a,z)<t$.
By Lemma~\ref{lem:cutopen},
\[
 (z,0)\in W_t(a)
 \subseteq\sint(\ua F)\subseteq I_F.
\]
Since $W_t(a)$ is Scott open,
$D\cap W_t(a)\ne\varnothing$.
Thus $D\cap I_F\ne\varnothing$.

Consequently, $I_F$ is Scott open.
Since $I_F\subseteq\ua F$, we conclude that
\[
 I_F=\sint(\ua F).
\]
\end{proof}

\begin{remark}
The Scott interior formula in
Theorem~\ref{thm:finitecover} holds independently
of the quasicontinuity of $B_S(X)$.
This will be essential in establishing the local
criterion for a fin-basis in the next section.
In fact, for any nonempty subsets $F,H\subseteq B_S(X)$, applying
\eqref{eq:finitecover} to each member of $H$ yields
\[
 F\ll H
 \quad\Longleftrightarrow\quad
 H\subseteq\ua F\ \text{ and }\ K_H\subseteq O_F.
\]
Consequently, $\ua F$ is Scott open if and only if $K_F=O_F$,
even for infinite $F$. Finiteness in the next corollary ensures
compactness of $\ua F$ and closedness of $K_F$.
\end{remark}

\begin{cor}[Compact finite sets and compact elements]\label{cor:compactfinite}
For every $F\in\Fin(B_S(X))$ and $(x,r)\in B_S(X)$,
\begin{align}
 F\ll F&\quad\Longleftrightarrow\quad K_F=O_F,\label{eq:compactfinite}\\
 (x,r)\ll(x,r)&\quad\Longleftrightarrow\quad C(x,r)=\varnothing.
 \label{eq:compactpoint}
\end{align}
If $F\ll F$, then $K_F$ is clopen in $X$. No maximal element is compact.
\end{cor}
\begin{proof}
We have $F\ll F$ exactly when $F\ll f$ for every $f\in F$.
Applying~\eqref{eq:finitecover} to those $f$ gives $K_F\subseteq O_F$;
the opposite inclusion always holds. The common set is open and is a
finite union of closed sets. For a singleton the condition reduces to
$\clB(x,r)=B(x,r)$. At $r=0$ the sphere contains $x$.
\end{proof}

\begin{remark}[A weighted distance function]\label{prop:weighted}
The function $\phi_F(z)=\min_{(a,t)\in F}(d(a,z)-t)$ is $1$-Lipschitz,
since it is a finite minimum of $1$-Lipschitz functions. We have
\[
 (z,s)\in\ua F\ \Longleftrightarrow\ \phi_F(z)+s\leq0,\qquad
 O_F=\{\phi_F<0\},\qquad K_F=\{\phi_F\leq0\}.
\]
In particular, $F\ll F$ if and only if $\phi_F$ has no zero. When
$F=G\times\{t\}$, this function is $\min_{a\in G}d(a,\cdot)-t$,
a translate of the finite-set distance function in \cite{NgHo}.
\end{remark}

\begin{ex}[The order condition and the choice of radii]\label{ex:fullvsdiscrete}
Take $X=\R$, $S_+=\{2^{-n}:n\in\Nzero\}$ and $p=(0,1)$.
Open balls of radius $1/2$ centered at $-1,-1/2,0,1/2,1$ cover
$[-1,1]$, but none of the corresponding formal balls lies below $p$.
Thus the covering condition alone does not suffice.

In contrast, the set $F=\{p,(-1,1/2),(1,1/2)\}$ satisfies $F\ll p$
in $B_S(\R)$. In the full formal-ball poset $\R\times[0,\infty)$, the
chain $(0,1+1/n)$, $n\geq1$, has supremum $p$ but misses $\ua F$,
since every radius in $F$ is at most $1$. The same finite set is
therefore not way below $p$ in the full model.
\end{ex}

Theorem~\ref{thm:finitecover} characterizes when
a finite set of formal balls is way below a given
formal ball. We now consider the corresponding
quantitative problem.

In Example~\ref{ex:fullvsdiscrete}, the open ball
$B(0,1)$ covers all of $[-1,1]$ except its two
endpoints. Two open balls of radius $1/2$ suffice
to cover these endpoints, whereas no single open
ball of this radius can cover both.

This observation leads to the following question:
given a formal ball $p=(x,r)$ and a prescribed
scale $\delta<r$, how many formal balls, in
addition to $p$, are needed to approximate $p$?

To make the scale restriction precise, we require
that $\ua F\subseteq V_\delta(p)$, where
$V_\delta(p)$ is the Scott-open neighborhood
introduced in Lemma~\ref{lem:cutopen}.
Equivalently, every member of $F\setminus\ua p$
has radius at most $\delta$.

\begin{df}[Covering number of a formal ball]
\label{def:complexity}
For $A\subseteq X$ and $\delta>0$, let
$N^\circ(A,\delta)$ denote the least number of open
$\delta$-balls with centers in $X$ that cover $A$.
Set $N^\circ(\varnothing,\delta)=0$ and
$N^\circ(A,\delta)=\infty$ if no finite cover exists.

For $p=(x,r)\in B_S(X)$ and $r,\delta\in S_+$
with $\delta<r$, we define the
\emph{$\delta$-covering number} of $p$ by
\begin{equation}\label{eq:complexity}
 c_\delta(p)=
 \min\bigl\{|F|-1:
 F\in\Fin(B_S(X)),\ F\ll p,\
 \ua F\subseteq V_\delta(p)\bigr\},
\end{equation}
where $\min\varnothing=\infty$.
We also write $c_\delta(x,r)$ for $c_\delta((x,r))$.
\end{df}

The subtraction of one in~\eqref{eq:complexity}
accounts for the formal ball $p$ itself, which,
as we shall see below, belongs to every finite
set $F$ satisfying the conditions in
\eqref{eq:complexity}.

Since
\[
 \clB(x,r)\setminus B(x,r)=C(x,r),
\]
the open ball $B(x,r)$ already covers all of
$\clB(x,r)$ except its sphere. In view of
Theorem~\ref{thm:finitecover}, it is therefore
natural to relate $c_\delta(x,r)$ to the metric
covering number of $C(x,r)$.

Metric covering numbers and their logarithms are classical
\cite{KT}; what is specific to the discrete formal-ball model is
the following exact equality with an order-theoretically defined
finite approximation number.

\begin{thm}[Covering number formula]
\label{thm:entropy}
For all $x\in X$ and $r,\delta\in S_+$
with $\delta<r$, we have
\begin{equation}\label{eq:entropy}
 c_\delta(x,r)=N^\circ(C(x,r),\delta).
\end{equation}
\end{thm}
\begin{proof}
Let $p=(x,r)$ and let $F$ satisfy the conditions in~\eqref{eq:complexity}.
Choose $f\in F$ with $f\leq p$. Since $\rad(f)\geq r>\delta$ and
$f\in V_\delta(p)$, we must have $f\in\ua p$. Hence $f=p$.

For $(a,t)\in F\cap\ua p$ and $z\in C(x,r)$ we have
\[
 d(a,z)\geq r-d(x,a)\geq t.
\]
Thus none of these open balls meets the sphere. By
Theorem~\ref{thm:finitecover}, the balls from $F\setminus\ua p$ cover
it. Their radii are at most $\delta$, so replacing each radius by
$\delta$ gives $N^\circ(C(x,r),\delta)\leq |F|-1$.

Conversely, if $N$ open $\delta$-balls with centers $a_1,\ldots,a_N$
cover the sphere, let
\[
 F=\{p\}\cup\{(a_i,\delta):1\leq i\leq N\}.
\]
The open ball $B(x,r)$ covers $\clB(x,r)\setminus C(x,r)$, so
$F\ll p$. Also $\ua F\subseteq V_\delta(p)$, and $|F|-1\leq N$.
This includes $N=0$. If there is no finite cover, the first part shows
that no $F$ is admissible in~\eqref{eq:complexity} either.
\end{proof}

\section{Quasicontinuity, continuity and radius levels}\label{sec:levels}
We now apply the covering formulas obtained in
the preceding section to characterize the
quasicontinuity of $B_S(X)$ and to determine
the number of distinct radii needed for finite
approximation.

We first recall a classical local criterion for
quasicontinuity.

Let $P$ be a dcpo. By
\cite[Exercise~III-3.19(ii)]{CLD}, $P$ is
quasicontinuous if, for every $x\in U\in\sigma(P)$,
there exists a nonempty finite subset $F$ of $U$
such that
\[
 x\in\operatorname{int}_{\sigma(P)}(\ua F).
\]
Together with
\cite[Proposition~III-3.6]{CLD}, this yields a
topological characterization of quasicontinuity.

In the present setting, the Scott interior formula
established in Theorem~\ref{thm:finitecover}
allows us to replace the interior condition by
the finite-set way-below relation without assuming
quasicontinuity of $B_S(X)$.

We shall need the following refinement of this
criterion for a prescribed family of finite subsets
of $B_S(X)$.

\begin{lem}\label{lem:localbasis}
A family $\mathcal B\subseteq\Fin(B_S(X))$ is a fin-basis if and only if,
for every $p\in U\in\sigma(B_S(X))$, some $F\in\mathcal B$ satisfies
$F\ll p$ and $\ua F\subseteq U$.
\end{lem}
\begin{proof}
For necessity, suppose that $\mathcal B$ is a
fin-basis. Then $\mathcal B\cap\fin(p)$ approximates
$p$. Applying Lemma~\ref{lem:cofinal} to the
Scott-open neighborhood $U$ of $p$, we obtain
some $F\in\mathcal B\cap\fin(p)$ such that
$\ua F\subseteq U$.

Conversely, taking $U=B_S(X)$ shows that
$\mathcal B\cap\fin(p)$ is nonempty.
Let $F_1,F_2\in\mathcal B\cap\fin(p)$.
By the Scott interior formula in
Theorem~\ref{thm:finitecover}, the set
\[
 U=\sint(\ua F_1)\cap\sint(\ua F_2)
\]
is a Scott-open neighborhood of $p$.
Hence there exists $F\in\mathcal B$ such that
$F\ll p$ and
\[
 \ua F\subseteq U\subseteq\ua F_1\cap\ua F_2.
\]
Thus $\mathcal B\cap\fin(p)$ is Smyth directed.

For every $q\notin\ua p$, the set
$B_S(X)\setminus\da q$ is a Scott-open neighborhood
of $p$. By assumption, there exists
$F\in\mathcal B\cap\fin(p)$ such that
$q\notin\ua F$.
Consequently,
\[
 \bigcap_{F\in\mathcal B\cap\fin(p)}\ua F=\ua p.
\]
Therefore $\mathcal B$ is a fin-basis.
\end{proof}

\begin{lem}[Uniform choice of a small radius]\label{lem:uniformradius}
If $K\subseteq X$ is compact, $U\in\sigma(B_S(X))$ and
$K\times\{0\}\subseteq U$, then there is $\eta>0$ such that
$(z,t)\in U$ whenever $z\in K$, $t\in S_+$ and $t<\eta$.
\end{lem}
\begin{proof}
The assertion is trivial if $K=\varnothing$.
Suppose that $K\ne\varnothing$.

For each $z\in K$, since $(z,0)\in U$ and
\[
 \sup_{n\in\Nzero}(z,r_n)=(z,0)
\]
by Theorem~\ref{thm:dcpo}, the Scott openness
of $U$ yields some $u_z\in S_+$ such that
$(z,u_z)\in U$.

By compactness, there exist $z_1,\ldots,z_n\in K$
such that
\[
 K\subseteq\bigcup_{i=1}^{n}B(z_i,u_i/2),
 \qquad u_i=u_{z_i}.
\]
Put
\[
 \eta=\min_{1\leq i\leq n}\frac{u_i}{2}.
\]
Let $y\in K$ and $t\in S_+$ with $t<\eta$.
Choose $i$ such that $y\in B(z_i,u_i/2)$.
Then
\[
 d(z_i,y)+t
 <\frac{u_i}{2}+\frac{u_i}{2}
 =u_i.
\]
Hence $(z_i,u_i)\leq(y,t)$.
Since $(z_i,u_i)\in U$ and $U$ is an upper set,
we obtain $(y,t)\in U$.
\end{proof}

\begin{thm}[Sphere criterion]\label{thm:spheres}
The following conditions are equivalent:
\begin{enumerate}
\item $B_S(X)$ is quasicontinuous.
\item $c_\delta(x,r)<\infty$ for every $x\in X$ and all $r,\delta\in S_+$
      with $\delta<r$.
\item $C(x,r)$ is compact for every $x\in X$ and every $r\in S_+$.
\item $B_S(X)$ admits a fin-basis in which each member uses at most two
      distinct radii.
\end{enumerate}
\end{thm}
\begin{proof}
$(1)\Rightarrow(2)$. For $p=(x,r)$ and $0<\delta<r$ as in (2), apply
Lemma~\ref{lem:cofinal} to $\fin(p)$ and the Scott-open neighborhood
$V_\delta(p)$. The resulting finite set is admissible
in~\eqref{eq:complexity}.

$(2)\Rightarrow(3)$. By~\eqref{eq:entropy}, $C(x,r)$ has finite covers
by open balls at arbitrarily small positive scales. More precisely, for
$\varepsilon>0$ choose $\delta\in S_+$ with
$\delta<\min\{r,\varepsilon/2\}$. In each covering ball meeting the
sphere choose a point of the sphere. The open $\varepsilon$-balls about
these points cover the sphere. Thus it is totally bounded. It is also
complete, being closed in $X$, and hence compact.

$(3)\Rightarrow(4)$. Let $\mathcal B$ consist of all nonempty finite
sets of formal balls using at most two radii. Fix $p=(x,r)\in U$ with
$U$ Scott open. If $r=0$, choose $t\in S_+$ with $(x,t)\in U$.
Then $\{(x,t)\}\ll p$ by~\eqref{eq:finitecover}. If $r>0$ and
$C(x,r)=\varnothing$, take $F=\{p\}$ by~\eqref{eq:compactpoint}.

Suppose $r>0$ and $C=C(x,r)\ne\varnothing$. Every $(z,0)$ with $z\in C$
lies above $p$ and thus belongs to $U$. By Lemma~\ref{lem:uniformradius}
choose $t\in S_+$ with $t<r$ and $C\times\{t\}\subseteq U$.
By compactness there is a finite $E\subseteq C$ such that
$C\subseteq\bigcup_{a\in E}B(a,t)$. Put
\begin{equation}\label{eq:twolevel}
 F=\{p\}\cup(E\times\{t\}).
\end{equation}
Since $F\subseteq U$ and $U$ is upper, $\ua F\subseteq U$. The ball $B(x,r)$
and the open balls centered at $E$ cover $\clB(x,r)$, so $F\ll p$ by
Theorem~\ref{thm:finitecover}. Lemma~\ref{lem:localbasis} now shows that
$\mathcal B$ is a fin-basis.

$(4)\Rightarrow(1)$ follows from Proposition~\ref{prop:local}.
\end{proof}

\begin{remark}
The two radii in~\eqref{eq:twolevel} need not be the same for different
members of the basis. The uniform bound is on the number of levels used
by each member, not on the size of the member or on the total number of
levels used by the basis.
\end{remark}

Theorem~\ref{thm:spheres} shows that, whenever
$B_S(X)$ is quasicontinuous, it admits a fin-basis
in which each member uses at most two distinct
radii.

It is therefore natural to ask when a single
radius suffices for each member of a fin-basis.
As we shall see, this question is closely related
to the distance set of $X$ and to the
continuity and algebraicity of $B_S(X)$.

We recall that every algebraic dcpo is continuous.
More precisely, a dcpo $P$ is algebraic if and
only if it is continuous and, whenever $x\ll y$,
there exists a compact element $k\in P$ such that
\[
 x\leq k\leq y;
\]
see \cite[Proposition~I-4.3]{CLD}.

The converse implication from continuity to
algebraicity does not hold for arbitrary dcpos.
For instance, the unit interval $[0,1]$ with its
usual order is continuous but not algebraic.

We shall show that, for the discrete formal-ball
poset $B_S(X)$, continuity and algebraicity coincide.
Moreover, both properties can be characterized
in terms of the distance set of $X$ and the
existence of an equal-radius fin-basis.
\begin{thm}\label{thm:onelevel}
The following conditions are equivalent:
\begin{enumerate}
\item $B_S(X)$ has a fin-basis in which each member consists of balls of a
      common radius.
\item Every positive-radius element of $B_S(X)$ is compact.
\item $D(X)\cap S_+=\varnothing$.
\item $B_S(X)$ is algebraic.
\item $B_S(X)$ is continuous.
\end{enumerate}
\end{thm}
\begin{proof}
$(1)\Rightarrow(2)$  Fix $p=(x,r)$ with $r>0$ and take $\delta\in S_+$
with $\delta<r$. By Lemma~\ref{lem:localbasis} choose a basis member
$F\ll p$ with $\ua F\subseteq V_\delta(p)$. The first step in the
proof of Theorem~\ref{thm:entropy} gives $p\in F$. Every member of $F$
therefore has radius $r>\delta$ and belongs to $\ua p$. Comparable
formal balls of equal radius coincide, so $F=\{p\}$ and $p\ll p$.

$(2)\Leftrightarrow(3)$ is exactly~\eqref{eq:compactpoint} applied at
all positive levels.

$(2)\Rightarrow(4)$  At positive radius the element itself is the
greatest compact element below it. At $(x,0)$ the compact elements
$(x,r_n)$ form a chain with supremum $(x,0)$. Every compact
$k\leq(x,0)$ lies below some member of this chain, by compactness of
$k$. Hence the chain is cofinal among the compact elements below $(x,0)$.

$(4)\Rightarrow(5)$  This follows from the classical fact that every
algebraic dcpo is continuous
\cite[Proposition~I-4.3]{CLD}.

$(5)\Rightarrow(2)$ Suppose that $B_S(X)$ is continuous and let
$p\in B_S(X)$ have positive radius.
By continuity, the set
\[
 D_p=\{q\in B_S(X):q\ll p\}
\]
is directed and has supremum $p$.
Since directed suprema of positive radius are
attained by Theorem~\ref{thm:dcpo}, we have
$p\in D_p$. Thus $p\ll p$, showing that $p$
is compact.

$(4)\Rightarrow(1)$ follows by taking the singletons of all
compact elements. At each $p$, their generators below $p$ are directed
with supremum $p$, and the intersection of the corresponding principal
upper sets is $\ua p$.
\end{proof}

\begin{remark}
The implication $(5)\Rightarrow(4)$ follows
from the main theorem of \cite{JLL}, since every
chain in $B_S(X)$ is at most countable by
Proposition~\ref{prop:order}.
\end{remark}

\begin{cor}[Optimal number of radius levels]\label{cor:levels}
If $B_S(X)$ is quasicontinuous, then
\[
 \lambda(B_S(X)):=\min_{\mathcal B}\sup_{F\in\mathcal B}
    |\{\rad(f):f\in F\}|=
 \begin{cases}
  1,&D(X)\cap S_+=\varnothing,\\
  2,&D(X)\cap S_+\ne\varnothing,
 \end{cases}
\]
where $\mathcal B$ ranges over all fin-bases of $B_S(X)$.
\end{cor}
\begin{proof}
By Theorem~\ref{thm:spheres}, there exists a
fin-basis in which each member uses at most
two distinct radii. Since every member of a
fin-basis is nonempty, at least one radius is
necessary. Hence the minimum is well defined
and belongs to $\{1,2\}$.

By Theorem~\ref{thm:onelevel}, a fin-basis
using only one radius per member exists if
and only if $D(X)\cap S_+=\varnothing$.
The conclusion follows.
\end{proof}

\begin{remark}
An individual equal-radius approximation can exist even when no such
basis exists. In Example~\ref{ex:fullvsdiscrete}, the set
$\{(-1,1),(0,1),(1,1)\}$ is way below $(0,1)$, but it cannot refine
$V_\delta((0,1))$ for any $0<\delta<1$.
\end{remark}

\section{Scott topological properties}\label{sec:topology}

We next study the relation between the geometry of the admissible
spheres and the local topology of the Scott space. Write
$\Sigma P=(P,\sigma(P))$ for the Scott space of a dcpo $P$.
The specialization order of $\Sigma P$ is the original order.
Recall that a $T_0$ space is \emph{sober} if every nonempty
irreducible closed subset is the closure of a unique point.
A nonempty closed set is irreducible precisely when any two
open subsets meeting it have an intersection meeting it.
A space is \emph{Fr\'echet--Urysohn} if each point in the closure
of a subset is a limit of a sequence in that subset.

\subsection{Maximal elements, closure and sobriety}

For $U\subseteq B_S(X)$, set $U_0=\{x\in X:(x,0)\in U\}$. In particular,
$(\ua F)_0=K_F$ for finite $F$.

\begin{prop}\label{prop:max-topology}
The map $x\mapsto(x,0)$ is a homeomorphism from $X$ onto $\Max(B_S(X))$
with the relative Scott topology.
\end{prop}
\begin{proof}
The map is bijective by Proposition~\ref{prop:order}. By
Lemma~\ref{lem:cutopen}, the sets $W_\varepsilon(x)$ form a neighborhood
basis at $(x,0)$. Restricting these neighborhoods to the maximal elements,
we obtain
\[
 (W_\varepsilon(x))_0=B(x,\varepsilon).
\]
The assertion follows.
\end{proof}

The neighborhood basis at maximal elements yields a description of
the closure of an arbitrary subset in the entire Scott space.

\begin{prop}[Closure formula]\label{prop:closure}
For $A\subseteq B_S(X)$, put
\[
 M(A)=\{z\in X:\text{for every }\varepsilon>0,                  W_\varepsilon(z)\cap A\ne\varnothing\}.
\]
Then
\begin{equation}\label{eq:closure}
 \operatorname{cl}_{\sigma}A
 =\da A\ \cup\ \da(M(A)\times\{0\}).
\end{equation}
Equivalently, $p\in\operatorname{cl}_{\sigma}A$ if and only if some
$a\in A$ satisfies $p\leq a$, or there is a sequence $(a_n,t_n)\in A$
such that $t_n\to0$ and $a_n\to z$ for some $z\in X$ with
$p\leq(z,0)$.
\end{prop}
\begin{proof}
By Lemma~\ref{lem:cutopen}, $M(A)\times\{0\}$ is precisely the set
of maximal elements in $\operatorname{cl}_{\sigma}A$.
Scott-closed sets are lower sets, so the right-hand side of
\eqref{eq:closure} is contained in the left-hand side.

Conversely, take $p=(x,r)$ outside the right-hand side.
Then $\ua p\cap A=\varnothing$ and every $z\in\clB(x,r)$ lies
outside $M(A)$. For each such $z$, choose an $\varepsilon_z>0$
with $W_{\varepsilon_z}(z)\cap A=\varnothing$.
The upper set
\[
 U=\ua p\ \cup\!
     \bigcup_{z\in\clB(x,r)}W_{\varepsilon_z}(z)
\]
contains $p$ and is disjoint from $A$. Each maximal element of $U$
lies in one of the Scott-open sets $W_{\varepsilon_z}(z)$:
this is clear for the maximal elements of $\ua p$ by construction,
and for points in the union by definition. The Scott openness
test in Corollary~\ref{cor:open_test} gives $U\in\sigma(B_S(X))$.
Hence $p$ is not in the Scott closure of $A$.

Finally, for $z\in M(A)$, take $(a_n,t_n)\in A\cap W_{1/n}(z)$
for each $n\geq1$. Then both $t_n\to0$ and $a_n\to z$. Conversely,
a sequence satisfying these limits converges to $(z,0)$ in the
Scott topology by Lemma~\ref{lem:cutopen}, and hence $z\in M(A)$.
This establishes the equivalent formulation.
\end{proof}

\begin{thm}\label{thm:fu_sober}
For every nonempty complete metric space $X$, the Scott space
$\Sigma B_S(X)$ is Fr\'echet--Urysohn and sober.
\end{thm}
\begin{proof}
For the first assertion, let $p\in\operatorname{cl}_{\sigma}A$.
By Proposition~\ref{prop:closure}, either $p\leq a$ for some
$a\in A$, in which case the constant sequence at $a$ converges to
$p$, or a sequence in $A$ converges to a maximal element $(z,0)$
above $p$. Every Scott neighborhood of $p$ contains $(z,0)$
and is therefore a neighborhood of $(z,0)$; the same sequence
converges to $p$.

For sobriety, let $A$ be a nonempty irreducible Scott-closed set
and let $u=\inf\{\rad(q):q\in A\}$. If $u>0$, discreteness of
$S_+$ yields some $p\in A$ with $\rad(p)=u$.
For $0<\delta<u$, Lemma~\ref{lem:cutopen} gives the Scott-open
set $V_\delta(p)$ with $V_\delta(p)\cap A=\{p\}$:
any ball above $p$ with radius at least $u$ must equal $p$.
If some $q\in A$ were not below $p$, the Scott-open set
$B_S(X)\setminus\da p$ would meet $A$ but its intersection with
$V_\delta(p)$ would not. This contradicts irreducibility.
Thus $A=\da p$.

Suppose now that $u=0$. Choose $q_n=(x_n,t_n)\in A$ with
$t_n<1/n$ for each $n\geq1$. Since $q_n\in W_{2/n}(x_n)$,
irreducibility gives
\[
 A\cap W_{2/n}(x_n)\cap W_{2/m}(x_m)\ne\varnothing
 \qquad(n,m\geq1).
\]
By the triangle inequality, $d(x_n,x_m)<2/n+2/m$.
Completeness yields $x_n\to x\in X$.
By Lemma~\ref{lem:cutopen}, the sequence $q_n$ converges to $(x,0)$
in the Scott topology. Therefore $(x,0)\in A$.

For $p=(a,r)\in A$, suppose $p\not\leq(x,0)$, i.e.,
$d(a,x)>r$. Choose $\varepsilon>0$ such that
$r+2\varepsilon<d(a,x)$. Then the Scott-open sets
$W_{r+\varepsilon}(a)$ and $W_\varepsilon(x)$ meet $A$ at $p$
and $(x,0)$ respectively, but have empty intersection by the
triangle inequality. This contradicts irreducibility.
Thus $A=\da(x,0)$. Uniqueness of the generating point follows
from the $T_0$ property.
\end{proof}

\begin{remark}
In particular, $\Sigma B_S(X)$ is well-filtered, since every
sober space is well-filtered (a consequence of the
Hofmann--Mislove theorem; see \cite[Theorem~II-1.21]{CLD}).
Neither sobriety nor the Fr\'echet--Urysohn property requires
compact admissible spheres.
\end{remark}

\subsection{A pointwise compactness and countability criterion}

A point has a base of compact neighborhoods if every open
neighborhood contains a compact set that is itself a neighborhood
of the point. We use this convention for local compactness in
a possibly non-Hausdorff space. For local hypercompactness, the
compact neighborhoods can be chosen of the form $\ua F$ for
nonempty finite $F$ (with the point in their Scott interior).
A space is \emph{core-compact} if its lattice of open sets is
continuous; equivalently, for every open neighborhood $U$ of a
point $p$ there is an open neighborhood $V$ of $p$ with
$V\ll U$ in that lattice. We call the latter property at a
fixed $p$ core-compactness at $p$.

The next lemma will allow us to distinguish arbitrary small
neighborhoods at a point whose sphere is not compact.

\begin{lem}[Separated centers]\label{lem:separated}
Suppose that $(z_n)_{n\geq1}$ is an $\varepsilon$-separated sequence
in $X$ for some $\varepsilon>0$, so that
$d(z_n,z_m)\geq\varepsilon$ for $n\ne m$.
Let $s_n\in S_+$ and $q_n=(z_n,s_n)$.
For every $J\subseteq\{1,2,\ldots\}$, the lower set
\[
 L_J=\bigcup_{n\in J}\da q_n
\]
is Scott closed.
\end{lem}
\begin{proof}
Let $D\subseteq L_J$ be directed. If $\rad(\sup D)>0$,
then $\sup D\in D$ by Theorem~\ref{thm:dcpo}, so $\sup D\in L_J$.
Otherwise choose $b\in D$ with $2\rad(b)<\varepsilon$.
There is at least one $n\in J$ such that $b\leq q_n$.
There cannot be two such indices, since any two centers of
balls above $b$ have distance at most $2\rad(b)$.
For every $d\in D$ above $b$, some $q_m$ lies above $d$, and
then $b\leq q_m$, forcing $m=n$.
Thus the cofinal tail of $D$ above $b$ is bounded by $q_n$,
and $\sup D\leq q_n$. In particular, $\sup D\in L_J$.
This proves Scott closedness.
\end{proof}

\begin{thm}[Local sphere criterion]\label{thm:local_topology}
At $p=(x,r)\in B_S(X)$ with $r>0$, the following conditions
are equivalent:
\begin{enumerate}
\item $C(x,r)$ is compact.
\item $p$ has a neighborhood basis of sets $\ua F$ with
      $F\in\Fin(B_S(X))$ and $F\ll p$.
\item $p$ has a countable neighborhood basis in $\Sigma B_S(X)$.
\item $p$ has a basis of compact neighborhoods in $\Sigma B_S(X)$.
\item $\Sigma B_S(X)$ is core-compact at $p$.
\end{enumerate}
At every maximal element, conditions (2)--(5) hold without
any sphere compactness assumption.
\end{thm}
\begin{proof}
For $(1)\Rightarrow(2)$, fix a Scott-open neighborhood $U$ of $p$.
The construction in the proof of Theorem~\ref{thm:spheres},
$(3)\Rightarrow(4)$, uses only compactness of the single
sphere $C(x,r)$: it gives $F\ll p$ with
$\ua F\subseteq U$. Theorem~\ref{thm:finitecover} then shows that
$\ua F$ is a neighborhood of $p$.
Since every finitely generated upper set is Scott compact,
$(2)\Rightarrow(4)$ follows.

For $(4)\Rightarrow(5)$, take an arbitrary Scott-open neighborhood
$U$ of $p$ and choose a compact neighborhood $K\subseteq U$ of $p$.
Let $V$ be Scott open with $p\in V\subseteq K$.
Every directed family of Scott-open sets whose union contains
$U$ covers $K$, so by compactness and directedness one member
contains $K$, and hence contains $V$. Thus $V\ll U$ in the
lattice of Scott-open sets.

For $(1)\Rightarrow(3)$, let $r_n\downarrow0$ enumerate $S_+$ and put
\[
 U_n(p)=\ua p\ \cup\!
       \bigcup_{z\in C(x,r)} W_{r_n}(z),
 \qquad n\in\Nzero.
\]
These are Scott-open neighborhoods of $p$.
Indeed, a maximal element $(z,0)$ above $p$ with $d(x,z)<r$
has a $W$-neighborhood contained in $\ua p$, by the triangle
inequality; if $d(x,z)=r$, it is in $W_{r_n}(z)$. The remaining
maximal elements of $U_n(p)$ are already covered by the open
sets in the union. Apply Corollary~\ref{cor:open_test}.
If $U$ is Scott open and $p\in U$, Lemma~\ref{lem:uniformradius}
gives $\eta>0$ such that $(z,t)\in U$ for every $z\in C(x,r)$
and $t\in S_+$ with $t<\eta$.
Choose $r_n<\eta$; since $W_{r_n}(z)\subseteq\ua(z,r_n)$,
we get $U_n(p)\subseteq U$. Hence the $U_n(p)$ form a countable
neighborhood base (also for an empty sphere).

To prove $(3)\Rightarrow(1)$, suppose that $C(x,r)$ is not compact.
As it is a closed subset of a complete metric space, it is not
totally bounded. Choose an $\varepsilon$-separated sequence
$(z_n)_{n\geq1}$ in $C(x,r)$.
Suppose that $(U_n)_{n\geq1}$ is a countable Scott-open
neighborhood base at $p$. Because $(z_n,0)\geq p$, the chain
$(z_n,r_k)$ approaching $(z_n,0)$ meets $U_n$.
Thus choose $s_n\in S_+$ with $q_n=(z_n,s_n)\in U_n$.
None of the $q_n$ lies above $p$, since
$d(x,z_n)=r>r-s_n$. Lemma~\ref{lem:separated} now gives a
Scott-open neighborhood
\[
 U=B_S(X)\setminus\bigcup_{n\geq1}\da q_n
\]
of $p$. No $U_n$ is contained in $U$, as $q_n\in U_n\setminus U$.
This contradiction proves (1).

Finally, to prove $(5)\Rightarrow(1)$, suppose again that such
an $\varepsilon$-separated sequence exists in $C(x,r)$.
Choose $0<\delta<\min\{r,\varepsilon/2\}$.
If (5) holds, there is a Scott-open neighborhood $V$ of $p$
with $V\ll V_\delta(p)$ in the lattice of Scott-open sets.
Choose $q_n=(z_n,s_n)\in V$ with $s_n>0$, as above.
By Lemma~\ref{lem:separated} the sets
\[
 G_m=V_\delta(p)\setminus\bigcup_{n\geq m}\da q_n,
 \qquad m\geq1,
\]
are increasing Scott-open sets. Every point of $V_\delta(p)$
lies in some $G_m$: a point above $p$ cannot lie below a $q_n$,
while any other point of $V_\delta(p)$ has radius at most
$\delta$ and can lie below at most one $q_n$, since
$2\delta<\varepsilon$. Thus $\bigcup_{m\geq1}G_m=V_\delta(p)$.
But $q_m\in V\setminus G_m$ for every $m$, contradicting
$V\ll V_\delta(p)$. Therefore (5) implies (1).

For $p=(x,0)$, the $W_{r_n}(x)$ form a countable neighborhood
base by Lemma~\ref{lem:cutopen}. Also
$\{(x,r_n)\}\ll(x,0)$ by Theorem~\ref{thm:finitecover}, and
the compact principal upper sets $\ua(x,r_n)$ form a neighborhood
base by Scott openness and $\sup_n(x,r_n)=(x,0)$.
\end{proof}

\begin{cor}[Global equivalences]\label{cor:topological_equiv}
For a nonempty complete metric space $X$, the following
conditions are equivalent:
\begin{enumerate}
\item $B_S(X)$ is quasicontinuous.
\item $\Sigma B_S(X)$ is locally hypercompact.
\item $\Sigma B_S(X)$ is locally compact.
\item $\Sigma B_S(X)$ is first-countable.
\item $\Sigma B_S(X)$ is core-compact.
\item Every sphere $C(x,r)$ with $r\in S_+$ is compact.
\end{enumerate}
\end{cor}
\begin{proof}
The equivalence of (1) and (6) is Theorem~\ref{thm:spheres}.
The other equivalences follow by applying
Theorem~\ref{thm:local_topology} at each point; at maximal
elements no additional condition is required.
\end{proof}

\begin{cor}[Second-countability and separability]\label{cor:countability}
The Scott space $\Sigma B_S(X)$ is second-countable if and only if
$X$ is countable and all admissible positive-radius spheres are compact.
In that case $B_S(X)$ is quasialgebraic and its Scott space is
quasi-Polish; conversely, quasi-Polishness implies second-countability.
Moreover, $\Sigma B_S(X)$ is separable if and only if $X$ is separable.
\end{cor}
\begin{proof}
For any $r\in S_+$, the subspace $X\times\{r\}$ is discrete:
for $0<\delta<r$, the intersection of $V_\delta((x,r))$
with this level is $\{(x,r)\}$.
Second-countability therefore implies that $X$ is countable.
It also implies first-countability, so the spheres are compact
by Corollary~\ref{cor:topological_equiv}.

Conversely, if $X$ is countable and the spheres are compact,
then $B_S(X)$ is a countable quasicontinuous dcpo.
The sets $\sint(\ua F)$ for nonempty finite $F$ form a countable
basis by Theorem~\ref{thm:finitecover} and
Lemma~\ref{lem:localbasis}. Quasialgebraicity follows from Xu's
theorem that every countable quasicontinuous dcpo is
quasialgebraic \cite{Xu}, and quasi-Polishness follows from the
countable-dcpo equivalence theorem of Chen, Kou and Yang \cite{CKY}.
Every quasi-Polish space is second-countable by definition.

If $A$ is a countable dense subset of $X$, then $A\times\{0\}$
is dense in $\Sigma B_S(X)$: each nonempty Scott-open set contains
a maximal element, and its trace on $X$ is nonempty and open.
Conversely, if $D\subseteq B_S(X)$ is countable and Scott dense,
the set of its centers meets every nonempty metric open ball,
because $D\cap W_\varepsilon(x)\ne\varnothing$ for every $x\in X$
and $\varepsilon>0$. Hence the centers form a countable dense
subset of $X$.
\end{proof}

\begin{remark}
An uncountable proper metric space gives a quasicontinuous,
first-countable Scott space that is not second-countable.
An infinite-dimensional separable Banach space, by
Theorem~\ref{thm:banach} below, gives a separable sober
Fr\'echet--Urysohn Scott space which is neither first-countable
nor locally compact.
\end{remark}

\subsection{Compact saturated sets and coherence}

The previous results concern local compactness rather than compactness
of intersections of compact saturated sets. The latter property is
called \emph{coherence}. We now show that coherence imposes a different
geometric restriction on the base space. In a Scott space the saturated
subsets are exactly the upper sets.

\begin{thm}[Compact saturated sets]\label{thm:compact_saturated}
Let $K$ be an upper subset of $B_S(X)$, and for $r\in S_+$ put
\[
 M_r(K)=\{p\in\Min K:\rad(p)=r\},
\]
where $\Min K$ denotes the set of minimal elements of $K$.
\begin{enumerate}
\item If $K$ is Scott compact, then $K_0$ is closed and bounded in
$X$, and $M_r(K)$ is finite for each $r\in S_+$.
\item If $K_0$ is compact in $X$ and $M_r(K)$ is finite for each
$r\in S_+$, then $K$ is Scott compact.
\item If $X$ is proper, then $K$ is Scott compact if and only if
$K_0$ is closed and bounded and every $M_r(K)$ is finite.
\end{enumerate}
\end{thm}
\begin{proof}
We may assume $K\ne\varnothing$. For (1), let $z\in X\setminus K_0$.
For each $p=(a,t)\in K$, upperness gives $d(a,z)>t$. Choose
$\varepsilon_p>0$ with $t+2\varepsilon_p<d(a,z)$.
The Scott-open neighborhood $W_{t+\varepsilon_p}(a)$ of $p$ is
disjoint from $W_{\varepsilon_p}(z)$ by the triangle inequality.
By compactness, finitely many such neighborhoods cover $K$.
Taking the minimum of their positive $\varepsilon_p$'s gives
$\varepsilon>0$ with $K\cap W_\varepsilon(z)=\varnothing$.
In particular, $K_0\cap B(z,\varepsilon)=\varnothing$, proving
closedness. For a fixed $x_*\in X$, the increasing open sets
$W_n(x_*)$, $n\geq1$, cover the entire poset. Hence $K$ lies in
one of them and $K_0$ is bounded.

Fix $r\in S_+$ and choose $\delta\in S_+$ with $\delta<r$.
The sets $V_\delta(p)$ for $p\in K$ cover $K$. If $q\in M_r(K)$
belongs to $V_\delta(p)$, then $p\leq q$ and minimality gives $p=q$.
A finite subcover thus requires $M_r(K)$ to be finite.

For (2), let $\mathcal U$ be a Scott-open cover of $K$.
At each $z\in K_0$, select $U_z\in\mathcal U$ and $\varepsilon_z>0$
with $W_{\varepsilon_z}(z)\subseteq U_z$
(Lemma~\ref{lem:cutopen}). By compactness of $K_0$, finitely many
balls $B(z_i,\varepsilon_{z_i}/2)$ cover $K_0$. Put
$\delta=\min_i\varepsilon_{z_i}/2>0$. Every $(a,t)\in K$
with $t<\delta$ belongs to some $W_{\varepsilon_{z_i}}(z_i)$,
since $a\in K_0$ by upperness.

Each $(a,t)\in K$ with $t\geq\delta$ lies above a minimal
element of $K$ of radius at least $\delta$: a strict descent
increases the radius and can use only finitely many radius levels
above $t$. There are only finitely many such minimal elements, by
the hypothesis on $M_r(K)$ and the finiteness of the set of radii
at least $\delta$. Select one member of $\mathcal U$ containing
each of these elements. Their union covers all of $K$ not already
covered by the sets $U_{z_i}$, because Scott-open sets are upper.
This proves compactness. Finally, (3) follows from (1) and (2),
since closed bounded subsets of a proper metric space are compact.
\end{proof}

\begin{cor}[Compactness and coherence]\label{cor:coherence}
For any nonempty complete metric space $X$ the following hold.
\begin{enumerate}
\item $\Sigma B_S(X)$ is compact if and only if $X$ is finite.
\item If $\Sigma B_S(X)$ is coherent, then $X$ is discrete.
\item If $X$ is proper, then $\Sigma B_S(X)$ is coherent if and only
if $X$ is discrete. In particular, for a compact metric space $X$,
coherence is equivalent to finiteness of $X$.
\end{enumerate}
\end{cor}
\begin{proof}
Write $S_+=\{r_n:n\in\Nzero\}$ with $r_n>r_{n+1}$.
For (1), the minimal elements of the entire poset include all
$(x,r_0)$, $x\in X$. Theorem~\ref{thm:compact_saturated}(1)
gives necessity. Conversely, if $X$ is finite then the entire
poset is the finite union of compact principal upper sets
$\ua(x,r_0)$, $x\in X$.

For (2), suppose that $x$ is a nonisolated point of $X$. Choose
$0<\varepsilon<(r_0-r_1)/2$ and a point
$y\in B(x,\varepsilon)\setminus\{x\}$. The upper set
\[
 K=\ua(x,r_0)\cap\ua(y,r_0)
\]
contains $(z,r_1)$ for every $z\in B(x,\varepsilon)$, by the
triangle inequality. No element of radius $r_0$ belongs to $K$,
since $x\ne y$. Since there are no admissible radii strictly
between $r_0$ and $r_1$, each of these elements $(z,r_1)$ is
minimal in $K$. The ball $B(x,\varepsilon)$ is infinite, so
Theorem~\ref{thm:compact_saturated}(1) implies that $K$ is not
compact. This contradicts coherence.

For (3), assume that $X$ is proper and discrete. If $K$ and $L$
are compact saturated subsets, their traces $K_0$ and $L_0$
are compact by Theorem~\ref{thm:compact_saturated}, hence finite.
The trace of the upper set $K\cap L$ is finite, and at any fixed
radius there are only finitely many possible centers of its elements,
all lying in its trace. Part (2) of that theorem gives compactness
of $K\cap L$. This proves coherence. A compact discrete space is
finite, giving the last assertion.
\end{proof}

\begin{remark}
Lawson \cite{Lawson} studied when the unrestricted formal-ball
model is an FS-domain. In the restricted model, even properness of
the metric space does not suffice for coherence. In particular, the
dyadic formal-ball poset over the unit interval gives a locally
hypercompact sober Scott space that is neither compact nor coherent.
\end{remark}

\section{Quasialgebraicity and zero-dimensionality}\label{sec:qa}
Having characterized quasicontinuity and
continuity, we now turn to quasialgebraicity.
Our first objective is to reduce the verification
of quasialgebraicity to the maximal elements
of $B_S(X)$ under the assumption of
quasicontinuity.

Recall that a dcpo $P$ is quasialgebraic if and
only if, for every $x\in U\in\sigma(P)$, there
exists a nonempty finite subset $F$ of $P$ such that
\[
 F\ll F
 \qquad\text{and}\qquad
 x\in\ua F\subseteq U;
\]
see Proposition~\ref{prop:local} and
\cite[Exercise~III-3.24]{CLD}.

In general, this criterion requires the existence
of suitable compact finite sets at every element
of $P$. For the discrete formal-ball poset, it is
therefore natural to ask whether it suffices to
verify this condition only at maximal elements.

We shall show that this is indeed the case whenever
$B_S(X)$ is quasicontinuous. We use the identification of the
maximal elements with $X$ from Proposition~\ref{prop:max-topology}.

\begin{cor}\label{cor:zero}
If $B_S(X)$ is quasialgebraic, then $X$ is zero-dimensional.
\end{cor}
\begin{proof}
By Proposition~\ref{prop:local}, the sets $\ua F$, where
$F\in\Fin(B_S(X))$ and $F\ll F$, form a basis for the Scott
topology of $B_S(X)$.

Restricting this basis to the maximal elements and
applying Proposition~\ref{prop:max-topology}, we obtain
a basis for the topology of $X$ consisting of sets
of the form
\[
 (\ua F)_0=K_F=\bigcup_{(a,t)\in F}\clB(a,t).
\]
Each such set is closed in $X$, since it is a finite
union of closed balls.
Hence $X$ has a basis of clopen sets and is therefore
zero-dimensional.
\end{proof}

\begin{thm}[Maximal-element criterion]\label{thm:maxqa}
Assume that $B_S(X)$ is quasicontinuous. The following are equivalent:
\begin{enumerate}
\item $B_S(X)$ is quasialgebraic.
\item Whenever $(x,0)\in U\in\sigma(B_S(X))$, there is an $F\in\Fin(B_S(X))$
      with $F\ll F$ and $(x,0)\in\ua F\subseteq U$.
\item For every $x\in X$ and $\varepsilon>0$ there are finitely many
      pairs $(a_i,t_i)\in X\times S_+$, $1\leq i\leq k$, such that
      $d(x,a_i)+t_i<\varepsilon$ for all $i$ and
      \begin{equation}\label{eq:metricqa}
       x\in\bigcup_{i=1}^k B(a_i,t_i)
         =\bigcup_{i=1}^k\clB(a_i,t_i).
      \end{equation}
\end{enumerate}
\end{thm}
\begin{proof}
$(1)\Rightarrow(2)$ follows immediately from
Proposition~\ref{prop:local}.

$(2)\Rightarrow(3)$ Fix $x\in X$ and $\varepsilon>0$.
Applying (2) to $W_\varepsilon(x)$, we obtain
$F\in\Fin(B_S(X))$ such that
\[
 F\ll F,\qquad
 (x,0)\in\ua F\subseteq W_\varepsilon(x).
\]
By~\eqref{eq:compactfinite}, we have
$x\in K_F=O_F$.

Put $F'=F\cap(X\times S_+)$.
Since $B(a,0)=\varnothing$ for every $a\in X$,
we obtain
\[
 O_F=O_{F'}\subseteq K_{F'}
 \subseteq K_F=O_F.
\]
Hence $x\in O_{F'}=K_{F'}$.
In particular, $F'$ is nonempty.
Writing
\[
 F'=\{(a_i,t_i):1\leq i\leq k\},
\]
we have $d(x,a_i)+t_i<\varepsilon$ for every $i$,
since $F'\subseteq W_\varepsilon(x)$.
This proves (3).

$(3)\Rightarrow(2)$ Let $(x,0)\in U\in\sigma(B_S(X))$.
By Lemma~\ref{lem:cutopen}, choose
$\varepsilon>0$ such that
$W_\varepsilon(x)\subseteq U$.
Applying (3), put
\[
 F=\{(a_i,t_i):1\leq i\leq k\}.
\]
Since $d(x,a_i)+t_i<\varepsilon$ for every $i$,
we have
\[
 F\subseteq W_\varepsilon(x)\subseteq U.
\]
Moreover,~\eqref{eq:metricqa} gives
$x\in O_F=K_F$.
Thus $F\ll F$ by~\eqref{eq:compactfinite}
and $(x,0)\in\ua F$.
Since $U$ is an upper set, it follows that
\[
 (x,0)\in\ua F\subseteq U.
\]

$(2)\Rightarrow(1)$ Let $p=(x,r)\in U\in\sigma(B_S(X))$
with $r>0$. For each $z\in C(x,r)$ we have $(z,0)\in U$, so choose
$F_z\ll F_z$ as in (2), with $(z,0)\in\ua F_z\subseteq U$. The open
sets $O_{F_z}=K_{F_z}$ cover the sphere. By Theorem~\ref{thm:spheres}
it is compact; take a finite subcover indexed by $z_1,\ldots,z_m$.
Set
\[
 F=\{p\}\cup\bigcup_{j=1}^m F_{z_j},\qquad
 K=\bigcup_{j=1}^m K_{F_{z_j}}.
\]
For the empty sphere we take $m=0$. Since $C(x,r)\subseteq K$,
\[
 K_F=\clB(x,r)\cup K=B(x,r)\cup K=O_F.
\]
Thus $F\ll F$ and $p\in\ua F\subseteq U$. Together with (2), this
proves (1) by Proposition~\ref{prop:local}.
\end{proof}

Corollary~\ref{cor:zero} shows that
zero-dimensionality of $X$ is necessary for
quasialgebraicity of $B_S(X)$.

We next investigate whether this condition,
together with quasicontinuity of $B_S(X)$, is
also sufficient. We show that this is indeed
the case when $X$ is locally compact.

For this purpose, we first establish a
representation of compact clopen subsets of
$X$ by finitely many metric balls of a
common admissible radius.

\begin{lem}[Representing compact clopen sets]\label{lem:clopenballs}
Suppose that $K\subseteq X$ is nonempty, compact and open, and that
$K\times\{0\}\subseteq U\in\sigma(B_S(X))$. For each $\varepsilon>0$,
there exist $t\in S_+$ with $t<\varepsilon$ and a finite $E\subseteq K$
such that
\begin{equation}\label{eq:clopenballs}
 E\times\{t\}\subseteq U,\qquad
 K=\bigcup_{a\in E}B(a,t)=\bigcup_{a\in E}\clB(a,t).
\end{equation}
\end{lem}
\begin{proof}
Let $\eta$ be as in Lemma~\ref{lem:uniformradius}. If $X\setminus K$ is
nonempty, the continuous function $z\mapsto\dist(z,X\setminus K)$ has
a strictly positive minimum on $K$. Choose $t\in S_+$ smaller than
this minimum and than both $\varepsilon$ and $\eta$, omitting the first
constraint if $K=X$. Then $\clB(a,t)\subseteq K$ and $(a,t)\in U$ for
every $a\in K$. Finitely many open $t$-balls centered in $K$ cover $K$,
which proves~\eqref{eq:clopenballs}.
\end{proof}

\begin{thm}[Locally compact base spaces]\label{thm:qa}
Suppose that $X$ is locally compact. Then $B_S(X)$ is quasialgebraic if
and only if $X$ is zero-dimensional and every sphere $C(x,r)$ with
$r\in S_+$ is compact. In this case $B_S(X)$ has a fin-basis of compact
finite sets using at most two radii per member. At maximal elements,
compact finite sets of a single radius suffice locally.
\end{thm}
\begin{proof}
Necessity follows from Proposition~\ref{prop:local},
Corollary~\ref{cor:zero} and Theorem~\ref{thm:spheres}. For sufficiency, assume the two metric
conditions. Each open neighborhood $O$ of $x$ contains a compact clopen
neighborhood of $x$: choose an open $V$ with $x\in V\subseteq\overline V
\subseteq O$ and $\overline V$ compact, and then choose a clopen
$K$ with $x\in K\subseteq V$. This $K$ is closed in $\overline V$.

By Theorem~\ref{thm:spheres} the model is quasicontinuous. Given
$(x,0)\in U\in\sigma(B_S(X))$, choose a compact clopen $K$ with
$x\in K\subseteq U_0$, using Proposition~\ref{prop:max-topology}.
Lemma~\ref{lem:clopenballs} gives $F=E\times\{t\}\subseteq U$ with
$K_F=O_F=K$. Thus $F\ll F$ and $(x,0)\in\ua F\subseteq U$.
Theorem~\ref{thm:maxqa} gives quasialgebraicity.

For the bound on the number of radii, take $p=(x,r)\in U$ with $r>0$.
If $C(x,r)$ is empty, use $\{p\}$. Otherwise cover the compact sphere
by finitely many compact clopen neighborhoods contained in $U_0$ and
let $K$ be their union. Apply Lemma~\ref{lem:clopenballs} with
$\varepsilon=r$. For $F=\{p\}\cup(E\times\{t\})$ we have
$K_F=O_F=B(x,r)\cup K$, since $C(x,r)\subseteq K$. Hence $F\ll F$
and $p\in\ua F\subseteq U$. By Lemma~\ref{lem:localbasis}, all compact
finite sets using at most two radii form a fin-basis.
\end{proof}

The characterization obtained in
Theorem~\ref{thm:qa} takes a particularly
simple form for proper metric spaces.
Indeed, every proper metric space is locally
compact, and every metric sphere is compact,
being a closed subset of a compact closed ball.
Consequently, the compactness condition in
Theorem~\ref{thm:qa} is automatically satisfied.

We recall two classical results concerning
zero-dimensionality and disconnectedness.
A topological space is called
\emph{hereditarily disconnected} if every nonempty
connected subset is a singleton.

Every zero-dimensional space is hereditarily
disconnected \cite[Theorem~6.2.1]{Engelking}.
Conversely, every nonempty hereditarily disconnected
locally compact Hausdorff space is zero-dimensional
\cite[Theorem~6.2.9]{Engelking}.

These results allow us to express quasialgebraicity
of the formal-ball poset of a proper metric space
in terms of its compact connected subsets.

\begin{cor}[Proper base spaces]\label{thm:proper}
If $X$ is proper, then $B_S(X)$ is quasicontinuous.
Moreover, the following conditions are equivalent:
\begin{enumerate}
\item $B_S(X)$ is quasialgebraic.
\item $X$ is zero-dimensional.
\item Every nonempty compact connected subset of $X$
      is a singleton.
\end{enumerate}
\end{cor}
\begin{proof}
Since $X$ is proper, every sphere is compact,
being closed and bounded.
Thus $B_S(X)$ is quasicontinuous by
Theorem~\ref{thm:spheres}.

$(1)\Leftrightarrow(2)$ Since $X$ is locally compact and every admissible
sphere is compact, the equivalence follows from
Theorem~\ref{thm:qa}.

$(2)\Rightarrow(3)$ By \cite[Theorem~6.2.1]{Engelking}, every
zero-dimensional space is hereditarily disconnected.
In particular, every nonempty compact connected
subset of $X$ is a singleton.

$(3)\Rightarrow(2)$ Let $x\in O$, where $O$ is open in $X$.
Choose $r>0$ such that
\[
 x\in B(x,r)\subseteq\clB(x,r)\subseteq O.
\]
Put $K=\clB(x,r)$. Since $X$ is proper, $K$ is compact.
Every connected component of $K$ is compact and
connected, and hence is a singleton by (3).
Thus $K$ is hereditarily disconnected.

Applying \cite[Theorem~6.2.9]{Engelking} to $K$,
we conclude that $K$ is zero-dimensional.
Consequently, there exists a clopen subset $H$ of
$K$ such that
\[
 x\in H\subseteq B(x,r).
\]
Since $K$ is closed in $X$, so is $H$.
On the other hand, $H$ is relatively open in $K$,
so $H=K\cap V$ for some open subset $V$ of $X$.
As $H\subseteq B(x,r)\subseteq K$, we obtain
\[
 H=B(x,r)\cap V.
\]
Hence $H$ is also open in $X$.

Therefore, every open neighborhood of $x$ contains
a clopen neighborhood of $x$, proving that $X$
is zero-dimensional.
\end{proof}

The following examples illustrate the roles of
sphere compactness, zero-dimensionality and
the choice of admissible radii in the preceding
characterizations.
\begin{ex}[Sphere compactness and the choice of radii]
\label{ex:nonproper}
Let $X$ be an infinite set with two distinguished points $a,b$. Set
$d(a,b)=d(b,a)=2$, give all other distinct pairs distance $1$, and put
$d(x,x)=0$. This is a metric, since the two shorter sides of any
triangle with three distinct vertices sum to at least $2$. Take
\[
 S_+=\{2\}\cup\{2^{-n}:n\geq1\}.
\]
The space is complete, locally compact and discrete. All admissible
positive-radius spheres are empty or singletons, but $\clB(x,2)=X$ is
not compact. The model is quasialgebraic by Theorem~\ref{thm:qa} and
not algebraic by Theorem~\ref{thm:onelevel}, since $d(a,b)=2\in S_+$.
If we add $1$ to $S_+$, the sphere $C(a,1)=X\setminus\{a,b\}$ is an
infinite discrete space, so the new model is not even quasicontinuous.
\end{ex}

\begin{ex}[Quasialgebraicity and rescaling the metric]
\label{ex:cantor}
Let $X=\{0,1\}^{\Nzero}$ and $S_+=\{2^{-n}:n\in\Nzero\}$. For $x\ne y$
define
\[
 n(x,y)=\min\{j\in\Nzero:x_j\ne y_j\},\qquad
 d(x,y)=2^{-n(x,y)},
\]
and set $d(x,x)=0$. Agreement on initial blocks gives the ultrametric
inequality. Cylinders fixing an initial block form a clopen basis.
A Cauchy sequence stabilizes on each finite initial block and therefore
converges. There are only finitely many cylinders for each block length
$k$, and their diameters are at most $2^{-k}$. Thus $X$ is compact and
zero-dimensional. Corollary~\ref{thm:proper} gives quasialgebraicity.
Changing bit $n$ of $x$ produces a point of $C(x,2^{-n})$, so no
positive-radius ball is compact as an element of $B_S(X)$. Since the
maximal elements are not compact either, $B_S(X)$ has no compact elements.

Now replace $d$ by $d'=3d$, keeping the set
$S$ of admissible radii unchanged.
The metrics $d$ and $d'$ induce the same topology,
and $(X,d')$ remains compact and zero-dimensional.
However,
\[
 D_{d'}(X)\cap S_+=\varnothing,
\]
since no number of the form $3\cdot2^{-n}$ is
an integral power of $2$.
By Theorem~\ref{thm:onelevel}, the resulting
formal-ball poset is algebraic.

Thus, for proper metric spaces, quasialgebraicity
of the formal-ball poset is determined by the
topology of the base space, whereas algebraicity
need not be preserved even under a constant
rescaling of the metric.
\end{ex}

\subsection{Complete ultrametric spaces}

Local compactness in Theorem~\ref{thm:qa} can be omitted for
ultrametric spaces. Recall that a metric is an \emph{ultrametric}
if $d(x,z)\leq\max\{d(x,y),d(y,z)\}$ for all $x,y,z$.
Ultrametric spaces are zero-dimensional, but need not be locally
compact. The following result makes use of the fact that a
small closed ball centered on a sphere stays in that sphere.

\begin{thm}\label{thm:ultrametric}
If $(X,d)$ is a nonempty complete ultrametric space, the following
conditions are equivalent:
\begin{enumerate}
\item $B_S(X)$ is quasicontinuous.
\item $B_S(X)$ is quasialgebraic.
\item Every sphere $C(x,r)$ with $r\in S_+$ is compact.
\end{enumerate}
Under these conditions, compact finite sets using at most two
radii form a fin-basis.
\end{thm}
\begin{proof}
The implications $(2)\Rightarrow(1)\Rightarrow(3)$ follow from
Proposition~\ref{prop:local} and Theorem~\ref{thm:spheres}.
Assume (3). We first consider $p=(x,r)$ of positive radius and
a Scott-open neighborhood $U$ of $p$.
If $C(x,r)=\varnothing$, $\{p\}$ is a compact finite set.
Otherwise, by Lemma~\ref{lem:uniformradius} and compactness of the
sphere $C=C(x,r)$, take $t\in S_+$ with $t<r$ such that
$C\times\{t\}\subseteq U$, and choose a finite $E\subseteq C$
such that $C\subseteq\bigcup_{a\in E}B(a,t)$.
For each $a\in C$ we have $\clB(a,t)\subseteq C$: if $d(a,z)\leq t<r$,
then the ultrametric inequality in both directions gives
$d(x,z)=d(x,a)=r$. It follows that
\[
 \bigcup_{a\in E}B(a,t)=C=\bigcup_{a\in E}\clB(a,t).
\]
For $F=\{p\}\cup(E\times\{t\})$, we obtain
$K_F=B(x,r)\cup C=O_F$. Hence $F\ll F$ by
Corollary~\ref{cor:compactfinite}. Moreover, $p\in\ua F\subseteq U$.
In either case $F$ uses at most two radii.

For a maximal element $(x,0)$ and a Scott-open neighborhood
$U$ of it, choose $r\in S_+$ with $(x,r)\in U$. Applying the
positive-radius case produces a compact finite set $F$ with
$(x,0)\in\ua(x,r)\subseteq\ua F\subseteq U$.
Thus Proposition~\ref{prop:local} gives quasialgebraicity,
and Lemma~\ref{lem:localbasis} shows that the compact finite
sets using at most two radii form a fin-basis.
\end{proof}

\begin{ex}[A non-locally-compact ultrametric base]
\label{ex:nonlocal_ultra}
Let $Y=\Nzero^{\Nzero}$ with the ultrametric
$d_Y(y,y')=3\cdot 2^{-(n+2)}$ for distinct $y,y'$, where
$n$ is the first index at which they differ.
Let $Z=\{0,1\}^{\Nzero}$ with the ultrametric of
Example~\ref{ex:cantor}. On the disjoint union
$X=Y\mathbin{\dot\cup} Z$, retain the two metrics and set
$d(y,z)=2$ for $y\in Y$, $z\in Z$.
This is a complete ultrametric space: both components are
complete, and they are separated by a distance of $2$.
The space is not locally compact at any point of $Y$, since
every cylinder in $Y$ contains infinitely many points with
a fixed positive pairwise distance (vary the first unfixed
coordinate), and hence no cylinder has compact closure.

Choose $S_+=\{2^{-n}:n\in\Nzero\}$.
For a center in $Y$, all admissible spheres are empty, since
neither $2$ nor any number $3\cdot2^{-(n+2)}$ belongs to $S_+$.
For a center in $Z$, all admissible spheres are closed subsets
of the compact component $Z$. Thus $B_S(X)$ is quasialgebraic
by Theorem~\ref{thm:ultrametric}. It is not algebraic by
Theorem~\ref{thm:onelevel}, since every $2^{-n}$ occurs as a
distance in $Z$. This illustrates the ultrametric criterion
beyond the locally compact case.
\end{ex}

For general complete metric spaces, the maximal-element criterion
(Theorem~\ref{thm:maxqa}) is exact. It remains natural to ask
whether its metric finite-union condition follows solely from
zero-dimensionality and compactness of the admissible spheres.

\section{Applications to Xu's questions and normed spaces}\label{sec:apps}

We conclude our investigation with several
applications of the preceding results.
We first construct a family of counterexamples
to Xu's two questions and discuss the role of
forbidden substructures. We then turn to
Banach spaces and obtain quantitative covering
estimates in Euclidean spaces.

Write $I=[0,1]$ with the usual order. Here $I$ is a dcpo with its Scott
topology, not the metric base space of Example~\ref{ex:interval}.
A \emph{sub-dcpo} of $P$ carries the induced order and is closed under
suprema in $P$ of its directed subsets. A dcpo $Q$ is a
\emph{Scott-continuous retract} of $P$ if Scott-continuous maps
$e:Q\to P$ and $\rho:P\to Q$ satisfy $\rho\circ e=\operatorname{id}_Q$.
In that case $e$ is an order embedding, since $e(u)\leq e(v)$ implies
$u=\rho(e(u))\leq\rho(e(v))=v$. Its image is a sub-dcpo.

We recall a classical representation theorem for
continuous domains. By
\cite[Theorem~I-4.17]{CLD}, every continuous
dcpo is a Scott-continuous retract of an algebraic
dcpo.

In the opposite direction, Jia, Li and Luan
\cite{JLL} proved that every continuous dcpo that
is not algebraic admits the unit interval $[0,1]$
as a Scott-continuous retract.

These results highlight the relationship between
algebraicity, continuity and Scott-continuous
retractions. In the setting of quasicontinuous
dcpos, Xu \cite[Questions~3.6 and~3.7]{Xu} asked whether every
nonquasialgebraic quasicontinuous dcpo contains the unit interval
as a Scott-continuous retract or as a sub-dcpo. Shen, Xi and Zhao
\cite[Proposition~4.3]{SXZ} proved more generally that for any dcpo
the existence of a chain order-isomorphic to the rationals, of an
interval sub-dcpo, and of an interval Scott-continuous retract are
equivalent. Our examples exclude even an order-embedded copy of
the interval.

The following corollary provides a family of
counterexamples arising from proper metric spaces.

\begin{cor}[A family of examples for Xu's two questions]\label{cor:xu}
If $X$ is a proper metric space that is not zero-dimensional, then $B_S(X)$
is quasicontinuous but not quasialgebraic. It contains no subposet
order-isomorphic to $I$. In particular, $I$ is neither isomorphic to a
sub-dcpo of $B_S(X)$ nor a Scott-continuous retract of $B_S(X)$.
Nevertheless, there is a Scott-continuous surjection from $B_S(X)$
onto $I$.
\end{cor}
\begin{proof}
The first assertion is Corollary~\ref{thm:proper}. By
Proposition~\ref{prop:order}, every chain in $B_S(X)$ is at most countable.
An embedding of $I$ would give an uncountable chain. The two remaining
claims follow because either property would supply such an embedding.

By Corollary~\ref{thm:proper}, $X$ has a compact connected subset
$C$ containing distinct points $a,b$. Put $L=d(a,b)>0$ and define
\[
 f(z)=\min\{1,d(a,z)/L\},\qquad
 h(z,t)=\max\{0,f(z)-t/L\}.
\]
The function $f:X\to[0,1]$ is $1/L$-Lipschitz and takes every
value in $[0,1]$ on $C$, since $f(a)=0$, $f(b)=1$ and $C$ is
connected. The map $h:B_S(X)\to I$ is monotone by the Lipschitz
inequality. It preserves directed suprema: if the supremum has
positive radius it is attained, while for a supremum $(z,0)$
one can choose an increasing sequence of elements of the directed
set with radii tending to zero and centers converging to $z$
(Theorem~\ref{thm:dcpo}). The values of $h$ on this sequence
converge to $h(z,0)=f(z)$. Monotonicity then gives preservation
of the supremum. Hence $h$ is Scott continuous and it is
surjective by its restriction to the maximal elements. This is a
special case of the Lipschitz-function construction for full formal
balls discussed in \cite{GLNg}, with the range truncated at zero.
\end{proof}

\begin{ex}[A compact finite set in a nonquasialgebraic dcpo]\label{ex:interval}
Let $X=[0,1]$ with the Euclidean metric and
$S_+=\{2^{-n}:n\in\Nzero\}$. By Corollary~\ref{thm:proper}, $B_S(X)$ is
quasicontinuous but not quasialgebraic. Still, $F=\{(0,1),(1,1)\}$
satisfies $O_F=[0,1)\cup(0,1]=[0,1]=K_F$ and hence $F\ll F$.
In fact, for every compact finite set $G$ of $B_S(X)$,
the set $K_G$ is nonempty and clopen in $X$.
Since $X$ is connected, we have $K_G=X$.
Consequently, no such $K_G$ can be contained in
a proper open neighborhood of a point.
\end{ex}

Shen, Xi and Zhao \cite{SXZ} constructed a
quasicontinuous dcpo from finite binary words
and the binary-value map, whereas Chen, Kou and
Yang \cite{CKY} constructed a complete lattice
from selected closed subsets of the unit interval
ordered by reverse inclusion.

As in Example~\ref{ex:interval}, both constructions
exploit the connectedness of $[0,1]$ to establish
nonquasialgebraicity and the countability of
chains to exclude an order-embedded copy of
$[0,1]$; see
\cite[Proposition~3.14, Theorem~3.15 and
Lemma~3.16]{SXZ} and
\cite[Propositions~5.10 and~5.12]{CKY}.

In our formal-ball model, the countability of
chains follows from the countability of the
admissible radius levels, independently of $X$
(Proposition~\ref{prop:order}).
For proper metric spaces, Corollary~\ref{thm:proper}
identifies a necessary and sufficient condition
for nonquasialgebraicity, namely the existence of
a nonsingleton compact connected subset of $X$.

This yields a family of counterexamples to both
of Xu's questions without requiring $X$ itself
to be connected.

The relationship between our construction and
that of Shen, Xi and Zhao goes beyond the
similarity of the arguments above.
For the choice of the metric space and admissible
radii in Example~\ref{ex:interval}, their dcpo
admits a natural representation as a sub-dcpo
of $B_S(X)$.

\begin{prop}[A formal-ball representation of the
binary-expansion order]
\label{prop:sxz}
Let $X=[0,1]$ with the Euclidean metric and
let
\[
 S_+=\{2^{-n}:n\in\Nzero\}.
\]
Then the dcpo constructed by Shen, Xi and Zhao
in \cite[Section~3]{SXZ} is order-isomorphic
to a proper sub-dcpo of $B_S(X)$ containing
all maximal elements of $B_S(X)$.
\end{prop}

\begin{proof}
Recall from \cite[Section~3]{SXZ} that their
dcpo is defined on the disjoint union
\[
 P=2^{<\omega}\mathbin{\dot\cup}[0,1],
\]
where $2^{<\omega}$ denotes the set of all
finite binary words.

For a finite binary word $s$, let $[s]$ denote
the set of all infinite binary sequences
extending $s$, and let
\[
 \pi:2^\omega\longrightarrow[0,1],
 \qquad
 \pi(\alpha)=
 \sum_{j=0}^{\infty}\frac{\alpha_j}{2^{j+1}}
\]
be the binary-value map.

Writing $\preceq$ for the prefix order, the
order on $P$ is given by
\begin{align*}
 s\leq_P t
 &\quad\Longleftrightarrow\quad s\preceq t,\\
 s\leq_P x
 &\quad\Longleftrightarrow\quad x\in\pi([s]),\\
 x\leq_P y
 &\quad\Longleftrightarrow\quad x=y,
\end{align*}
where $s,t\in 2^{<\omega}$ and $x,y\in[0,1]$.
No other comparabilities are imposed.

For $s=(s_0,\ldots,s_{n-1})\in 2^n$, put
\[
 a_s=\sum_{j=0}^{n-1}\frac{s_j}{2^{j+1}},
 \qquad
 \rho_s=2^{-(n+1)},
 \qquad
 c_s=a_s+\rho_s,
\]
where the empty sum is understood to be zero.
Then
\[
 \pi([s])
 =[a_s,a_s+2^{-n}]
 =[c_s-\rho_s,c_s+\rho_s]
 =\clB(c_s,\rho_s).
\]

Define $\Phi:P\longrightarrow B_S(X)$ by
\[
 \Phi(s)=(c_s,\rho_s)
 \quad(s\in 2^{<\omega}),
 \qquad
 \Phi(x)=(x,0)
 \quad(x\in[0,1]).
\]

We first show that $\Phi$ is an order embedding.
Since the dyadic intervals corresponding to
incomparable binary words have disjoint interiors,
for any $s,t\in 2^{<\omega}$ we have
\begin{align*}
 s\leq_P t
 &\Longleftrightarrow s\preceq t\\
 &\Longleftrightarrow \pi([t])\subseteq\pi([s])\\
 &\Longleftrightarrow |c_s-c_t|\leq\rho_s-\rho_t\\
 &\Longleftrightarrow \Phi(s)\leq\Phi(t).
\end{align*}
Moreover, for $s\in 2^{<\omega}$ and $x\in[0,1]$,
\begin{align*}
 s\leq_P x
 &\Longleftrightarrow x\in\pi([s])\\
 &\Longleftrightarrow |c_s-x|\leq\rho_s\\
 &\Longleftrightarrow \Phi(s)\leq\Phi(x).
\end{align*}
Distinct zero-radius formal balls are incomparable,
and no zero-radius formal ball lies below a
positive-radius formal ball.
Thus $\Phi$ preserves and reflects the order.

It remains to show that $\Phi(P)$ is closed
under directed suprema in $B_S(X)$.
Let $D\subseteq\Phi(P)$ be directed and write
\[
 \sup_{B_S(X)}D=(x,r).
\]
If $r>0$, then Theorem~\ref{thm:dcpo} gives
\[
 (x,r)\in D\subseteq\Phi(P).
\]
If $r=0$, then
\[
 (x,0)=\Phi(x)\in\Phi(P).
\]
Hence $\Phi(P)$ is a sub-dcpo of $B_S(X)$.

Finally, $\Phi(P)$ contains every zero-radius
formal ball, whereas all its positive-radius
members have radius at most $1/2$.
In particular, $(0,1)\notin\Phi(P)$.
Therefore $\Phi(P)$ is a proper sub-dcpo
of $B_S(X)$ containing all its maximal elements.
\end{proof}
The embedding in Proposition~\ref{prop:sxz}
need not preserve the way-below relation.
Indeed, the empty word $\epsilon$ is the least
element of $P$ and is therefore compact.
However,
\[
 \Phi(\epsilon)=\left(\frac12,\frac12\right),
 \qquad
 C\left(\frac12,\frac12\right)=\{0,1\}.
\]
By Corollary~\ref{cor:compactfinite},
$\Phi(\epsilon)$ is not compact in $B_S(X)$.
Thus compactness of elements need not be
preserved by the inclusion of a sub-dcpo,
even when the sub-dcpo contains all maximal
elements of the ambient dcpo.

Chen, Kou and Yang's construction admits a related representation,
with an additional greatest element. For a poset $P$, write
$P^\top$ for $P$ with a fresh greatest element $\top$ adjoined.
If $P$ is a dcpo, so is $P^\top$, and directed suprema in $P$
are unchanged.

\begin{prop}[A formal-ball representation of the interval lattice]
\label{prop:cky}
Let $X=[0,1]$ and $S_+=\{2^{-n}:n\in\Nzero\}$.
The complete lattice constructed by Chen, Kou and Yang in
\cite[Definition~4.1]{CKY} is order-isomorphic to a proper sub-dcpo
of $B_S(X)^\top$.
\end{prop}
\begin{proof}
Their lattice consists of the closed intervals
\[
 J_{n,k}=\left[\max\{0,(k-1)2^{-n}\},\,
               \min\{1,(k+1)2^{-n}\}\right]
 \quad(n\geq1,\ 0\leq k\leq2^n),
\]
the singleton subsets of $[0,1]$, and the empty set, ordered by
reverse inclusion. Every nonempty interval $[a,b]$ in this
collection has midpoint $(a+b)/2$ and half-length $(b-a)/2$ in
$S$ (including zero for singletons). For $J_{n,k}$ the half-length
is either $2^{-n}$ or $2^{-(n+1)}$. Define
\[
 \Psi([a,b])=\left(\frac{a+b}{2},\frac{b-a}{2}\right),
 \qquad \Psi(\varnothing)=\top.
\]
For intervals $[a,b]$ and $[c,d]$ in $[0,1]$, reverse
inclusion is equivalent to the inequality between their midpoint
distance and the difference of their half-lengths. Thus $\Psi$
is an order embedding, including the empty set.

A directed subset of its image containing $\top$ has supremum
$\top$. Otherwise its supremum is computed in $B_S(X)$.
If the radius is positive, the supremum belongs to the directed
set by Theorem~\ref{thm:dcpo}; if it is zero, it belongs to the
image because all singletons occur. Hence the image is a sub-dcpo.
It is proper since $(0,1)$ is not the image of any interval
or of $\varnothing$.
\end{proof}

\begin{remark}
Propositions~\ref{prop:sxz} and~\ref{prop:cky} identify both
interval constructions inside the same enlarged dyadic model.
The finite-set approximation relation computed in \cite{CKY}
concerns its selected interval lattice rather than the dcpo with
all centers at every admissible level. The embeddings do not assert
that the Scott topologies of sub-dcpos are the relative Scott
topologies, nor that second-countability
is inherited by the ambient space. In fact, the example of
Chen, Kou and Yang is second-countable, whereas the Scott space
of $B_S([0,1])$ is not (Corollary~\ref{cor:countability}).
\end{remark}

The preceding propositions also lead naturally
to the question of whether quasialgebraicity
is inherited by sub-dcpos or by Scott-continuous
retracts. The following remark shows that neither
preservation property holds in general.
\begin{remark}[Quasialgebraicity and forbidden substructures]
Corollary~\ref{cor:xu} shows that neither the
existence of a Scott-continuous retract isomorphic
to $I$ nor that of a sub-dcpo isomorphic to $I$
is necessary for nonquasialgebraicity.
Neither condition is sufficient either.

Since $I$ is a continuous dcpo, the representation
theorem recalled above
\cite[Theorem~I-4.17]{CLD} yields an algebraic dcpo
$A$ and Scott-continuous maps
\[
 e:I\longrightarrow A
 \quad\text{and}\quad
 \rho:A\longrightarrow I
\]
such that $\rho\circ e=\operatorname{id}_I$.
Thus $I$ is a Scott-continuous retract of $A$,
and $e(I)$ is a sub-dcpo of $A$ isomorphic to $I$.
Nevertheless, $A$ is quasialgebraic, since every
algebraic dcpo is quasialgebraic.

Consequently, within the class of quasicontinuous
dcpos, the occurrence of $I$ as a Scott-continuous
retract or as a sub-dcpo is neither necessary nor
sufficient for nonquasialgebraicity.

The same example also shows that quasialgebraicity
is inherited neither by Scott-continuous retracts
nor by sub-dcpos, even within the class of continuous
dcpos. Indeed, $I$ itself is not quasialgebraic.
To see this, let $F\in\Fin(I)$ and put $m=\min F$.
If $m>0$, then $[0,m)$ is a directed set with
supremum $m$ that is disjoint from $\ua F$.
If $m=0$, then $\ua F=I$. Hence
\[
 F\ll F\quad\Longleftrightarrow\quad \min F=0.
\]
It follows that, for every $x\in(0,1]$,
\[
 \bigcap_{F\in\cfin(x)}\ua F
 =I\ne\ua x,
\]
so that $I$ is not quasialgebraic.

More generally, quasialgebraicity cannot be
characterized, within the class of quasicontinuous
dcpos, by excluding any fixed family of dcpos
as Scott-continuous retracts or as sub-dcpos.
Indeed, every Scott-continuous retract of $I$
is also a Scott-continuous retract of $A$,
and every sub-dcpo of $I$ is isomorphic to a
sub-dcpo of $A$. Thus any such forbidden
substructure that rules out $I$ would also
rule out the algebraic dcpo $A$, a contradiction.
\end{remark}

We now apply the sphere criterion and the
covering number formula to Banach spaces.
In this setting, the compactness of spheres
is closely related to finite-dimensionality.

We first recall some classical results from
functional analysis.

Let $E$ be a real or complex normed linear space and let
\[
 S_E=\{v\in E:\|v\|=1\}
\]
denote its unit sphere.

By \cite[Theorem~1.4.28]{ZhangLin},
$E$ is finite-dimensional if and only if its unit sphere
$S_E$ is sequentially compact, or equivalently, compact
in the norm topology.

Moreover, every finite-dimensional linear subspace of
a normed linear space is closed
\cite[Corollary~1.4.20]{ZhangLin}.

We shall also use Riesz's lemma
\cite[Lemma~1.4.31]{ZhangLin},
which states that if $M$ is a proper closed linear
subspace of $E$, then for every $0<\varepsilon<1$,
there exists a unit vector $v\in E$ such that
\[
 \|v-y\|\geq 1-\varepsilon
 \qquad\text{for all }y\in M.
\]

The first result allows us to characterize
quasicontinuity of $B_S(E)$ in terms of the dimension
of $E$, while the latter two yield a quantitative
obstruction to finite approximation in
infinite-dimensional spaces.

\begin{thm}[Banach spaces]\label{thm:banach}
Let $E$ be a real or complex Banach space with its norm metric.
\begin{enumerate}
\item $B_S(E)$ is quasicontinuous if and only if $E$ is
      finite-dimensional.

\item If $E$ is infinite-dimensional, then
      $c_\delta(0,r)=\infty$ for every $r,\delta\in S_+$
      with $\delta<r$.

\item If $E\ne\{0\}$, then $B_S(E)$ has no nonempty
      compact finite sets. In particular, it is not
      quasialgebraic. If, in addition, $E$ is
      finite-dimensional, then $B_S(E)$ is quasicontinuous
      but neither continuous nor algebraic.
\end{enumerate}
\end{thm}
\begin{proof}
(1) For every $x\in E$ and $r>0$, we have
\[
 C(x,r)=x+rS_E.
\]
Since translations and dilations by positive scalars
are homeomorphisms of $E$, every positive-radius sphere
is homeomorphic to $S_E$.

By Theorem~\ref{thm:spheres}, $B_S(E)$ is quasicontinuous
if and only if $S_E$ is compact. The characterization
of finite-dimensional normed spaces recalled above
\cite[Theorem~1.4.28]{ZhangLin} now yields (1).

(2) Suppose that $E$ is infinite-dimensional.
Fix $r,\delta\in S_+$ with $\delta<r$, and let
$a_1,\ldots,a_N\in E$ be arbitrary. Put
\[
 M=\operatorname{span}\{a_1,\ldots,a_N\}.
\]
Since $M$ is finite-dimensional, it is closed by
\cite[Corollary~1.4.20]{ZhangLin}.
Moreover, $M$ is a proper subspace of $E$, since
$E$ is infinite-dimensional.

Choose $0<\varepsilon<1-\delta/r$.
Applying Riesz's lemma
\cite[Lemma~1.4.31]{ZhangLin} to $M$, we obtain
a unit vector $v\in E$ such that
\[
 \|v-y\|\geq 1-\varepsilon
 \qquad\text{for all }y\in M.
\]
Since $a_i/r\in M$ for every $1\leq i\leq N$, we have
\[
 \|rv-a_i\|
 =r\left\|v-\frac{a_i}{r}\right\|
 \geq r(1-\varepsilon)>\delta.
\]
Consequently,
\[
 rv\in C(0,r)\setminus
 \bigcup_{i=1}^{N}B(a_i,\delta).
\]
As the centers $a_1,\ldots,a_N$ were arbitrary,
the sphere $C(0,r)$ cannot be covered by finitely
many open $\delta$-balls. Thus
\[
 c_\delta(0,r)=N^\circ(C(0,r),\delta)=\infty
\]
by Theorem~\ref{thm:entropy}.

(3) Suppose that $E\ne\{0\}$.
If $F\ll F$ for some $F\in\Fin(B_S(E))$, then
$K_F$ is a nonempty clopen subset of $E$ by
Corollary~\ref{cor:compactfinite}.
Moreover, $K_F$ is bounded, since it is a finite
union of closed balls.

Since $E$ is connected, we must have $K_F=E$,
contradicting the unboundedness of $E$.
Hence $B_S(E)$ has no nonempty compact finite sets
and is therefore not quasialgebraic.

Finally, for any unit vector $v\in E$, we have
$x+rv\in C(x,r)$ for every $x\in E$ and $r>0$.
It follows from Theorem~\ref{thm:onelevel} that
$B_S(E)$ is neither continuous nor algebraic.
If $E$ is finite-dimensional, its quasicontinuity
follows from (1).
\end{proof}

\begin{remark}
For $E=\{0\}$, all positive-radius spheres are empty and $B_S(E)$ is
algebraic. For nonzero $E$, the proof that there is no compact finite
set uses only connectedness and unboundedness of the metric space.
Example~\ref{ex:interval} shows why connectedness alone is not enough.
\end{remark}

Theorem~\ref{thm:banach} characterizes
finite-dimensionality of a Banach space in
terms of the quasicontinuity of its formal-ball
poset.

In finite-dimensional normed spaces, the covering numbers
contain more precise information. We shall
show that their asymptotic growth as the
admissible scale tends to zero determines
the dimension of the underlying space.

We begin with the following two-sided estimates.

\begin{thm}[Covering estimates in finite dimensions]\label{thm:euclidean}
Let $E$ be a normed space of finite real dimension $m\geq1$
(regarding a complex normed space as a real one). Equip $E$ with its
norm metric, and let $r,\delta\in S_+$ with $\delta<r$.
If $m\geq2$, then
\begin{equation}\label{eq:euclidean}
 \frac{m}{2^{m-1}}\left(\frac r\delta\right)^{m-1}
 \leq c_\delta(0,r)\leq
 2m\,3^{m-1}\left(\frac r\delta\right)^{m-1}.
\end{equation}
If $m=1$, then $c_\delta(0,r)=2$.
\end{thm}
\begin{proof}
By Theorem~\ref{thm:entropy}, it suffices to estimate the covering number
of $C(0,r)$ in $E$. Choose Lebesgue measure on the
underlying $m$-dimensional real vector space, so a norm ball of
radius $t>0$ has volume $v_Et^m$ with $0<v_E<\infty$.
Suppose $N$ open $\delta$-balls cover this sphere.
Any $z$ with $r-\delta<\|z\|<r+\delta$ has distance less than $\delta$
from its radial projection $rz/\|z\|$ onto the sphere. The open
$2\delta$-balls with the same centers therefore cover the entire shell.
Comparing volumes and cancelling $v_E$ gives
\[
 N(2\delta)^m\geq (r+\delta)^m-(r-\delta)^m
       \geq 2m r^{m-1}\delta,
\]
where the last inequality follows by the binomial theorem. This is the
lower bound.

For the upper bound, choose a maximal $\delta$-separated set $A$ on the
sphere, so that distinct points of $A$ are at distance at least $\delta$.
Such a set can be obtained by successively adding points: a finite
cover by open $\delta/2$-balls bounds the number of steps. Maximality
ensures that the open $\delta$-balls about $A$ cover the sphere. The
open $\delta/2$-balls about $A$ are disjoint and lie in the shell
$r-\delta/2<\|z\|<r+\delta/2$. Hence
\begin{align*}
 |A|(\delta/2)^m
 &\leq (r+\delta/2)^m-(r-\delta/2)^m\\
 &\leq m\delta(r+\delta/2)^{m-1}
 \leq m\delta(3r/2)^{m-1}.
\end{align*}
Dividing by $(\delta/2)^m$ gives the upper bound. For $m=1$ the sphere
consists of $-rv$ and $rv$ for a unit vector $v$; an open
$\delta$-ball cannot contain both, and two such balls suffice.
\end{proof}

\begin{cor}[Recovery of real dimension]\label{cor:dimension}
For a normed space $E$ of finite real dimension $m\geq1$
and each fixed $r\in S_+$,
\[
 m=1+\lim_{\substack{\delta\in S_+\\\delta\downarrow0}}
           \frac{\log c_\delta(0,r)}{\log(r/\delta)}.
\]
\end{cor}
\begin{proof}
For $m\geq2$, take logarithms in~\eqref{eq:euclidean} and divide by
$\log(r/\delta)$. Both bounds tend to $m-1$. For $m=1$, the numerator
is the constant $\log 2$.
\end{proof}

\begin{remark}
No restriction on the ratios $r_{n+1}/r_n$ is needed here, because the finite-dimensional bounds hold at every admissible scale. For a complex normed space of complex dimension $k$, the real
dimension recovered is $2k$. The formula uses the numerical radii. An order isomorphism
preserves the radius indices and the corresponding covering numbers,
as explained below, but need not preserve the numerical values
of the radii if the prescribed scale sets differ.
\end{remark}

\subsection{Order invariants and metric recovery}

The index of a positive radius admits a purely order-theoretic
description. For $p\in B_S(X)$ consider the supremum of the
lengths $k$ of strict chains $p_0<p_1<\cdots<p_k=p$.
For $p=(x,r_n)$ this length is exactly $n$: strict inequalities
require strictly decreasing radii, and the chain of balls with
center $x$ and radii $r_0,\ldots,r_n$ realizes the bound.
For $p=(x,0)$ the lengths are unbounded. Thus an order isomorphism
between two such posets carries the $n$th positive level onto the
$n$th positive level, and the zero level onto the zero level.
In particular, if the target radii are $t_0>t_1>\cdots\to0$,
such an isomorphism $\varphi$ carries $V_{r_k}(p)$ onto
$V_{t_k}(\varphi(p))$. It also preserves finite-set approximation,
so $c_{r_k}(p)=c_{t_k}(\varphi(p))$ whenever $p$ has radius
$r_n$ and $k>n$.

We now give a stronger reconstruction statement for geodesic
metric spaces, where every pair of points is joined by an
isometric copy of an interval of length equal to their distance.

\begin{prop}[Recovery of geodesic metrics]\label{prop:geodesic}
Suppose $X$ is a nonempty complete geodesic metric space.
Identify $X$ with the maximal elements of $B_S(X)$. For each
$n\in\Nzero$, join two distinct maximal elements by an edge
if they have a common lower bound of radius $r_n$. Let
$\ell_n(x,y)$ denote the minimum number of edges in a path
from $x$ to $y$, with $\ell_n(x,x)=0$. Then
\[
 d(x,y)=\lim_{n\to\infty}2r_n\ell_n(x,y).
\]
Consequently, if two complete geodesic metric spaces have
order-isomorphic discrete formal-ball posets for the same
set $S$, the induced bijection on their maximal elements
is an isometry.
\end{prop}
\begin{proof}
A common lower bound $(a,r_n)$ of $(x,0)$ and $(y,0)$
implies $d(x,y)\leq2r_n$. Conversely, if $d(x,y)\leq2r_n$,
a midpoint $a$ of a geodesic from $x$ to $y$ gives such
a bound. For distinct $x,y$, every path of $k$ edges between
them therefore gives $d(x,y)\leq2kr_n$. Subdividing a geodesic
into $\lceil d(x,y)/(2r_n)\rceil$ equal-length segments shows
that this lower bound for the number of edges is attained.
Hence
\[
 \ell_n(x,y)=\left\lceil\frac{d(x,y)}{2r_n}\right\rceil,
 \qquad d(x,y)\leq2r_n\ell_n(x,y)<d(x,y)+2r_n.
\]
The claimed limit follows, also when $x=y$.
The graphs are defined in terms of the order and the radius
indices, which are preserved by an order isomorphism. Multiplying
by the common numerical radii and taking the limit proves the
isometry assertion.
\end{proof}

\section{Conclusion}\label{sec:conclusion}

For discrete radii, finite approximation is governed by coverings
of metric spheres rather than of entire closed balls. Compactness
of all admissible spheres characterizes quasicontinuity, and also
first-countability, core-compactness and local compactness of the Scott space.
Sobriety and the Fr\'echet--Urysohn property hold for every complete
metric base, even if some spheres fail to be compact.
Emptiness of all admissible positive-radius spheres
characterizes both continuity and algebraicity.
The compactness criterion for upper sets reveals a further
distinction: a proper base gives local hypercompactness,
but coherence holds precisely when the base is discrete,
and compactness of the entire Scott space requires a finite base.

For a locally compact base with compact admissible spheres,
quasialgebraicity is equivalent to the existence of a clopen basis.
For ultrametric spaces we have the stronger equivalence between
quasicontinuity and quasialgebraicity.
Without either local compactness or an ultrametric assumption,
Theorem~\ref{thm:maxqa} gives a metric finite-cover criterion for
quasialgebraicity. We do not resolve the following question.

\begin{question}\label{q:qa_general}
Let $X$ be a zero-dimensional complete metric space such that
$C(x,r)$ is compact for every $x\in X$ and every $r\in S_+$.
Must $B_S(X)$ be quasialgebraic?
\end{question}

A positive answer would extend Theorem~\ref{thm:qa} to arbitrary
complete metric spaces. A negative answer would require a
zero-dimensional base for which the finite-union condition
\eqref{eq:metricqa} fails despite compactness of the spheres.

The number of distinct radii and the number of balls quantify
different features of approximation. In a finite-dimensional
normed space of real dimension $m\geq2$, two radii per basis
member suffice, whereas $c_\delta(0,r)$ grows on the order of
$(r/\delta)^{m-1}$. Finally, the interval examples show that
connectedness in the base can obstruct quasialgebraicity even
though the poset has only countable chains. The two earlier
interval counterexamples can both be represented via dyadic
formal balls. For geodesic bases the order together with the
prescribed numerical radii recovers not only the topology of
the maximal elements but also their metric.

%\clearpage

\end{document}